\pdfoutput=1
\documentclass[11pt]{article}

\usepackage[T1]{fontenc}
\usepackage[utf8]{inputenc}
\usepackage[margin=1in]{geometry}
\usepackage{amsmath,amssymb,amsfonts,amsthm,mathtools}

\usepackage{graphicx}
\usepackage{booktabs}
\usepackage{subcaption}
\usepackage{enumitem}
\usepackage{array,tabularx}
\usepackage{xcolor}
\usepackage{tikz,pgfplots}
\pgfplotsset{compat=1.18}
\newcolumntype{C}{>{\centering\arraybackslash}X}

\definecolor{deepblue}{RGB}{31,119,180}
\definecolor{darkmagenta}{RGB}{148,0,148}
\definecolor{forestgreen}{RGB}{34,139,34}
\definecolor{burntorange}{RGB}{204,85,0}
\definecolor{crimsonred}{RGB}{178,34,34}
\definecolor{royalpurple}{RGB}{102,51,153}
\definecolor{tealblue}{RGB}{0,128,128}
\definecolor{goldenrod}{RGB}{218,165,32}
\definecolor{slategray}{RGB}{112,128,144}
\definecolor{maroon}{RGB}{128,0,32}
\definecolor{navyblue}{RGB}{0,0,128}
\definecolor{olivegreen}{RGB}{85,107,47}
\definecolor{coralred}{RGB}{240,80,70}
\definecolor{steelblue}{RGB}{70,130,180}
\definecolor{darkcyan}{RGB}{0,139,139}
\definecolor{plum}{RGB}{142,69,133}

\newtheorem{theorem}{Theorem}
\newtheorem{lemma}{Lemma}
\newtheorem{proposition}{Proposition}
\newtheorem{corollary}{Corollary}
\theoremstyle{definition}
\newtheorem{definition}{Definition}
\newtheorem{assumption}{Assumption}
\theoremstyle{remark}
\newtheorem{remark}{Remark}

\providecommand{\keywords}[1]{\par\medskip\noindent\textbf{Keywords:} #1}

\usepackage[suppress]{color-edits} 

\addauthor{ae}{blue}
\addauthor{aek}{magenta}

\usepackage{authblk}

\usepackage[hidelinks]{hyperref}

\title{Kru\v{z}kov-Entropy Training of Unsupervised Neural Finite-Volume\\Solvers for Scalar Conservation Laws}

\author[1]{Abdessamad El Kabid\thanks{Corresponding author: \texttt{abdessamad.e@berkeley.edu}}}
\author[1]{Alexandre Bayen}
\author[2]{Benedetto Piccoli}
\affil[1]{University of California, Berkeley, Berkeley, CA, USA}
\affil[2]{Department of Mathematical Sciences, Rutgers University, Camden, NJ, USA}

\date{}

\begin{document}
\maketitle
\begin{abstract}
We introduce an unsupervised neural finite-volume method for scalar conservation laws trained with a Kružkov entropy penalty. Neural finite-volume methods replace the numerical flux in a conservative finite-volume scheme by a trainable neural network and can be trained without reference solutions by minimizing weak-form residuals. However, weak-form consistency alone does not select the physically admissible solution: after shocks form, scalar conservation laws may admit multiple weak solutions. To address this issue, we propose a weak-entropy loss derived from the Kružkov entropy inequalities.  Unlike a symmetric weak residual, which only enforces distributional consistency and may admit nonphysical weak solutions, the proposed weak-entropy objective penalizes violations of entropy admissibility and is therefore more biased towards the entropy solution rather than an arbitrary weak solution. 

We first recall that weak-form training can admit exact non-entropic minimizers. We then prove that (i) a weak-entropy residual vanishing on refined test and entropy banks forces the rollouts of arbitrary learned fluxes to converge to the entropy solution; (ii) on a fixed mesh, ReLU fluxes whose depth grows logarithmically in the target accuracy and the inverse mesh size achieve a weak-entropy loss arbitrarily close to that of the Lax--Friedrichs scheme, and hence arbitrarily small under mesh refinement; and (iii) for a finitely supported distribution of initial data, empirical minimizers of the loss are near-optimal with high probability.



\end{abstract}

\section{Introduction and related work}
Scalar conservation laws model the evolution of conserved quantities in applications such as traffic flow, fluid dynamics, and material transport. In this work we consider a class of one-dimensional problems of the form
\begin{equation}\label{eq:conslaw}
\partial_t u + \partial_x f(u) = 0
\quad \text{in } \mathbb{R}\times(0,T),
\qquad
u(\cdot,0)=u_0,
\end{equation}
where $u:\mathbb{R}\times(0,T)\to\mathbb{R}$ is the unknown state and $f$ is a sufficiently regular flux function \aekedit{for which a set of theoretical results can be obtained}.

A known difficulty is that solutions of \eqref{eq:conslaw} may develop discontinuities in finite time, even from smooth initial data. Once shocks form, the equation can no longer be interpreted pointwise. One therefore works with weak solutions, which satisfy the conservation law in distributional form. 

However, weak solutions are generally not unique. The physically meaningful solution is selected by additional entropy admissibility conditions. For scalar conservation laws, the Kružkov entropy inequalities provide a complete admissibility criterion and yield uniqueness of the entropy solution.


This nonuniqueness creates a specific challenge for unsupervised learning. A loss that enforces only the weak formulation can drive the distributional residual to zero, but this does not by itself rule out non-entropic weak solutions.

\paragraph{Neural PDE solvers.}

Recent years have seen a surge of methods combining deep networks with PDE structure.
Two broad approaches exist:
(i) \emph{residual-minimization} approaches such as PINNs~\cite{raissi2019physics}, and  
(ii) \emph{operator-learning} or \emph{neural-discretization} approaches~\cite{lu2021deeponet,li2021fno,lichtlé2025unfvsupervisedunsupervisedneural}.
For hyperbolic problems, PINNs struggle with shock formation and other discontinuities, and residual-based training without entropy information tends to converge to arbitrary weak solutions.
Operator-learning methods (DeepONet~\cite{lu2021deeponet}, FNO~\cite{li2021fno}) approximate solution operators but can require very large networks in the presence of discontinuities.

\paragraph{Entropy-aware neural methods.}

Entropy conditions have consequently been incorporated into neural PDE solvers to address the nonuniqueness of weak solutions. De Ryck, Mishra, and Molinaro~\cite{deryck2024wpinn} introduced weak physics-informed neural networks (wPINNs), which employ Kružkov entropy residuals within a min--max optimization framework and provide error estimates for approximating entropy solutions of scalar conservation laws. Their approach directly parametrizes the solution using a neural network, together with adversarially optimized test functions. Chaumet and Giesselmann~\cite{ChaumetGiesselmann2024} improved the dual-norm computation, the treatment of initial and boundary conditions, and extended the approach to systems. In contrast, our objective is to learn a numerical interface flux within a finite-volume discretization, rather than directly approximate the solution itself. Therefore, the model is a conservative finite-volume update that is trained once and applied to any initial datum, rather than one network per initial condition as in wPINNs.

\paragraph{Learned discretizations.}
Learning components of classical discretizations has been explored for data-driven coefficients of finite-difference stencils~\cite{BarSinai2019}, physics-aware finite-volume flux and state modules~\cite{Karlbauer2022FINN}, and learned finite-volume stencil reconstructions~\cite{Sun2023TSM}; these approaches are trained with reference data. Unsupervised operator learning without solution data has been proposed, e.g., through weak-form losses on spectral coefficients with exact enforcement of boundary conditions~\cite{Choi2024SCLON}. None of these methods targets entropy admissibility for conservation laws.


\paragraph{Neural finite-volume methods.}

A complementary direction is to integrate neural networks into classical numerical discretizations. The Neural Finite Volume Method (NFVM) and its unsupervised counterpart (UNFVM), introduced in~\cite{lichtlé2025unfvsupervisedunsupervisedneural}, replace numerical interface fluxes with trainable neural networks while retaining the finite-volume update structure. These methods support supervised training using reference solutions and unsupervised training through weak-form residual minimization, and have demonstrated competitive numerical performance. However, although the underlying flux-difference update is conservative,  weak-form objectives enforce only distributional conservation. Since weak solutions are not unique, such objectives do not by themselves exclude non-entropic weak solutions.

Related work by~\cite{liu2026entropyflux} develops neural entropy-stable conservative flux-form networks that learn conservation-law dynamics and associated entropy information from solution trajectories. Unlike this data-driven setting, we consider scalar conservation laws with a known physical flux and seek to train a neural numerical flux without reference solution trajectories.

The present work builds on the unsupervised neural finite-volume framework of~\cite{lichtlé2025unfvsupervisedunsupervisedneural} by incorporating Kružkov entropy inequalities directly into the training objective. Rather than minimizing only a symmetric weak-form residual, we penalize violations of sampled entropy inequalities through a one-sided loss. This provides a mechanism for discouraging non-entropic numerical behavior while retaining the finite-volume flux formulation.

\paragraph{Contributions.}

The main contributions of this work are:
\begin{itemize}
    \item We introduce a \emph{weak-entropy loss} for unsupervised neural finite-volume methods, based on one-sided penalties of Kružkov entropy residuals. 

    \item \aeedit{ We recall that weak-form training can admit exact non-entropic minimizers, and we show, using classical measure-valued arguments, that a weak-entropy residual vanishing on refined banks of tests and entropy levels forces the rollouts of arbitrary learned fluxes to converge to the entropy solution, with no monotonicity, consistency or BV assumption on the flux. For exact empirical minimizers on refined banks this yields consistency of entropy training (Corollary~\ref{cor:consistency}).
    }
    
    \item We establish approximation guarantees for the proposed loss. Under suitable regularity assumptions, we prove the existence of neural fluxes with arbitrarily small weak-entropy loss under mesh refinement. For a fixed mesh, the network depth grows logarithmically in the inverse tolerance and the inverse mesh size.

    \item We derive finite-sample generalization bounds for the weak-entropy objective. Under a finitely supported distribution of initial conditions and bounded-loss assumptions, we establish an excess-risk guarantee for exact empirical minimizers relative to the population optimum.

    \item We evaluate the method on scalar traffic conservation laws and compare it with supervised and weak-form unsupervised neural finite-volume methods, as well as classical numerical schemes. The experiments demonstrate reduced sampled entropy violations while maintaining competitive spacetime accuracy and efficient amortized inference.
\end{itemize}


\paragraph{Organization.}
Section~\ref{sec:setup} recalls scalar conservation laws, finite-volume schemes, and neural finite-volume parametrizations. Section~\ref{sec:entropy-loss} introduces the weak residual, the Kružkov entropy residual, and the proposed weak-entropy loss. Section~\ref{sec:theory} proves the main approximation and finite-sample guarantees. Section~\ref{sec:experiments} presents numerical experiments comparing weak-form and entropy-admissible unsupervised training. Sections~\ref{sec:discussion} and Section~\ref{sec:conclusion} conclude with limitations and future directions.

\section{Setup and notation}
\label{sec:setup}

For an integer $n\ge 1$ and an interval $I\subset\mathbb R$, we denote by
$W^{n,\infty}(I)$ the Sobolev space
\[
W^{n,\infty}(I)
:=
\left\{
g:I\to\mathbb R
\;:\;
D^k g\in L^\infty(I)
\text{ for every }0\le k\le n
\right\}.
\]
Its norm is
\[
\|g\|_{W^{n,\infty}(I)}
:=
\max_{0\le k\le n}
\|D^k g\|_{L^\infty(I)}.
\]
Similarly, for functions $G:I^2\to\mathbb R$, we write
\[
W^{n,\infty}(I^2)
:=
\left\{
G:I^2\to\mathbb R
\;:\;
D^\beta G\in L^\infty(I^2)
\text{ for every multi-index }\beta
\text{ with }|\beta|\le n
\right\},
\]
with norm
\[
\|G\|_{W^{n,\infty}(I^2)}
:=
\max_{|\beta|\le n}
\|D^\beta G\|_{L^\infty(I^2)}.
\]

\subsection{Scalar conservation laws and entropy solutions}

We assume that the solution takes values in a compact interval
\[
I=[0,u_{\max}]\subset\mathbb{R}, 
\]
and that $f \in W^{n,\infty}(I).$ 
Let $\mathcal{U}_0 \subset L^\infty(\mathbb{R};I)\cap BV(\mathbb{R};I)$ the set of admissible initial conditions and let $u_0\in \mathcal{U}_0$.
We say that a bounded locally integrable function $u$
is a weak solution of equation \eqref{eq:conslaw} if for every test function $\varphi \in \Phi \stackrel{\mathrm{def}}{=} C_c^1(\mathbb{R}\times[0,T))$,
the following integral identity holds:
\begin{equation}\label{eq:weak_form}
\int_0^T\!\!\int_{\mathbb{R}} \big( u\,\partial_t \varphi + f(u)\,\partial_x \varphi \big) \,dx\,dt + \int_{\mathbb{R}} u_0(x)\,\varphi(x,0) \,dx = 0.
\end{equation}

Since weak solutions are neither unique nor necessarily physically admissible, the work in~\cite{Kruzkov_1970} introduced entropy conditions that ensure more regularity on the solution. 

For each $c\in I$, the Kružkov entropy pair is
\[
\eta_c(u)=|u-c|,
\qquad
q_c(u)=(\operatorname{sgn}(u-c))\big(f(u)-f(c)\big).
\]
A weak solution $u$ is an entropy solution if, for every $c\in I$ and every nonnegative test function
$\varphi\in C_c^1(\mathbb{R}\times[0,T))$,
\begin{equation}\label{eq:kruzkov-ineq}
\int_0^T\!\!\int_{\mathbb{R}}
\left(
\eta_c(u)\,\partial_t\varphi
+
q_c(u)\,\partial_x\varphi
\right)\,dx\,dt
+
\int_{\mathbb{R}}\eta_c(u_0(x))\varphi(x,0)\,dx
\ge 0.
\end{equation}
In a broad sense, this set of conditions stipulates that for every constant reference state $k$, the distance from the solution $u$ to $k$ cannot increase in a way that violates the direction of information flow.

It has been proved \cite{Kruzkov_1970} that there exists a unique weak solution that satisfies the entropy inequalities, referred to as the entropy solution. Appendix~\ref{appdx:entropy} details the importance of entropy conditions and their interpretations. 

\subsection{Finite volume methods}
Finite volume methods discretize the spatial domain into control cells and evolve the cell averages in time using \emph{numerical fluxes} at cell interfaces. A numerical flux is a function
$
F:\;I\times I \to \mathbb{R},
$
which, given the left and right interface states $(u_L,u_R)$, returns an approximation of the physical flux crossing the interface. 

Let $\Delta x>0$ and $\Delta t>0$ be the spatial and temporal mesh sizes, and set cell centers $x_j=j\Delta x$ and time levels $t^n=n\Delta t$. The cell average of a (integrable) function $u$ over the $j$-th cell at time $t^n$ is
\[
u_j^n := \frac{1}{\Delta x}\int_{x_{j-1/2}}^{x_{j+1/2}} u(t^n,x)\,dx.
\]
A conservative one-step update reads
\begin{equation}\label{eq:fvm-update}
u_j^{n+1}
= u_j^n + \frac{\Delta t}{\Delta x}\Big( F(u_{j-1}^n,u_j^n) - F(u_j^n,u_{j+1}^n)\Big),
\end{equation}
where $F(u_L,u_R)$ is the numerical flux at the interface between the $j-1$ and $j$ cells.

Common examples of numerical fluxes are:
\begin{itemize}
  \item \textbf{Godunov flux.} $F_G(u_L,u_R)$ equals the exact interface flux obtained by solving the Riemann problem with left state $u_L$ and right state $u_R$.
  \item \textbf{Lax--Friedrichs flux.} Historically among the first fluxes developed for the class of PDEs we are considering. 
  \[
  F_{\mathrm{LxF}}(u_L,u_R)
  \;=\;
  \tfrac12\big( f(u_L)+f(u_R)\big) - \frac{\Delta x}{2\Delta t}\,(u_R-u_L),
  \]
  where the last term provides numerical diffusion. Under the usual CFL restriction
  \[
  \Delta t \le \frac{\Delta x}{\sup_{u\in I} |f'(u)|},
  \]
  the Lax--Friedrichs scheme is stable.
\end{itemize}

A numerical flux $F$ is said to be \emph{consistent} if $F(u,u)=f(u)$ for all $u\in I$, and it is \emph{monotone} if it is nondecreasing in the first argument and nonincreasing in the second. Classical results ~\cite{Sanders1983,CrandallMajda1980} show that monotone, consistent finite-volume schemes converge (as $\Delta x,\Delta t\to0$ satisfying the CFL condition) to the entropy solution of the scalar conservation law.

\subsection{Neural finite-volume parametrization}

In a neural finite-volume method, the numerical flux $F$ in \eqref{eq:fvm-update} is replaced by a trainable neural flux
\[
F_\theta:I\times I\to\mathbb{R},
\qquad \theta\in\Theta.
\]
Given an initial condition $u_0$, the finite-volume recursion with flux $F_\theta$ produces a piecewise-constant space-time function, which we denote by $u_\theta$.

\paragraph{NFVM update with clipping.}
An important property of many classical numerical fluxes is that they satisfy a discrete maximum principle: if the solution at time $n$ satisfies
\[
u^n\in[0,u_{\max}]^{\mathbb Z},
\]
then the update preserves this bound, i.e.,
\[
u^{n+1}\in[0,u_{\max}]^{\mathbb Z}.
\]
However, this is not necessarily the case for a learned neural flux. To enforce stability at each iteration, we apply the correction
\begin{equation}
\label{eq:nfvm-clipped-update}
u^{n+1}_j
=
\max\left\{
\min\left\{
u_j^n
+
\frac{\Delta t}{\Delta x}
\left(
F_\theta(u_{j-1}^n,u_j^n)
-
F_\theta(u_j^n,u_{j+1}^n)
\right),
u_{\max}
\right\},
0
\right\}.
\end{equation}
This ensures that the learned rollout remains in the admissible range:
\[
\forall n\in\mathbb N,\ \forall j\in\mathbb Z,
\qquad
u_j^n\in[0,u_{\max}].
\]

Classical maximum-principle-preserving schemes typically enforce such bounds through conservative mechanisms such as slope limiters or flux limiters~\cite{shu1997eno,zhang2011maximum,guermond2016invariant}. These techniques could also be incorporated into the neural finite-volume update. In this work, however, we use the simpler pointwise correction in \eqref{eq:nfvm-clipped-update}. This projection can break exact mass conservation when it is active.
Since the exact PDE solution remains in $[0,u_{\max}]$, clipping is triggered only when the learned update attempts to leave the physical range; thus, for accurate rollouts, the scheme remains effectively conservative except in regions where the learned update would otherwise become inadmissible.


\section{Weak-entropy functional and loss}
\label{sec:entropy-loss}

\subsection{Weak residual}
\label{subsec:Weak-residual}
Denote $\Phi = C_c^1(\mathbb{R}\times[0,T))$
the space of compactly supported test functions, and define the norm
\begin{equation}
\label{eq:test-norm}
\|\varphi\|_{\Phi}
=
\|\varphi\|_{W^{1,1}(\mathbb{R} \times (0,T))}
+
\|\varphi\|_{W^{1,\infty}(\mathbb{R} \times (0,T))}
+
\|\varphi(\cdot,0)\|_{L^1(\mathbb{R})}.
\end{equation}

\noindent
For $R>0$, define
\[
\Phi_R := \{ \varphi \in \Phi : \|\varphi\|_{\Phi} \le R \},
\qquad
\Phi_R^+ := \{ \varphi \in \Phi_R : \varphi \ge 0 \}.
\]

\noindent
For a trial solution $u_\theta$ and a test function $\varphi$, define the weak residual
\begin{equation}\label{eq:weak-loss}
\mathcal R[u_\theta;\varphi]
=
\int_0^T\!\!\int_{\mathbb{R}}
\left(
u_\theta\,\partial_t\varphi
+
f(u_\theta)\,\partial_x\varphi
\right)\,dx\,dt
+
\int_{\mathbb{R}}u_0(x)\varphi(x,0)\,dx.
\end{equation}

\noindent
The standard weak-form unsupervised loss is
\[
\mathcal L_{\mathrm{wk}}(\theta)
=
\mathbb E_{u_0\sim\mathcal U_0}
\mathbb E_{\varphi\sim\Phi_R}
\left[
\mathcal R[u_\theta;\varphi]^2
\right].
\]
Here and in the rest of the paper, the expectation over $u_0\sim\mathcal U_0$ and $\varphi\sim\Phi_R$ refer to discrete average sampling over finite subsets of $\mathcal U_0$ and $\Phi_R$ which will be elaborated later in this section.

The objective above enforces the equality~\eqref{eq:weak_form}, but it does not encode the one-sided entropy inequalities~\eqref{eq:kruzkov-ineq}.

\subsection{Weak-entropy loss} \label{subsec:entropyloss}
For $c\in I$ and $\varphi\in\Phi_R^+$, define
\[
\mathcal{E}_{\eta_c}[u_\theta;\varphi]
=
\int_0^T\!\!\int_{\mathbb{R}}
\left(
\eta_c(u_\theta)\,\partial_t\varphi
+
q_c(u_\theta)\,\partial_x\varphi
\right)\,dx\,dt
+
\int_{\mathbb{R}}
\eta_c(u_0(x))\varphi(x,0)\,dx.
\]
Entropy admissibility requires
\[
\mathcal{E}_{\eta_c}[u;\varphi]\ge0
\]
for all $c\in I$ and all nonnegative $\varphi$.

Using $(s)_+=\max\{s,0\}$, we define the weak-entropy loss
\begin{equation}\label{eq:wEnt-loss}
\mathcal L_{\mathrm{wEnt}}(\theta)
=
\mathbb E_{u_0\sim\mathcal U_0}
\mathbb E_{\varphi\sim\Phi_R^+}
\mathbb E_{\eta\sim \mathcal{K}}
\left[
\left(
-\mathcal{E}_{\eta}[u_\theta;\varphi]
\right)_+^2
\right],
\end{equation}
where $\mathcal K$ is a chosen collection of entropy functions. In practice, we use a finite set of entropy parameters
$c_1,\ldots,c_L\in I$. We also include the two affine conservation pairs
\[
(\eta_+,q_+)=(u,f(u)),
\qquad
(\eta_-,q_-)=(-u,-f(u)).
\]
which gives
\begin{equation}
\mathcal{K} = \{\eta_{c_\ell}\}_{\ell=1}^L \cup \{\eta_+(u)=u,\; \eta_-(u)=-u\}.
\end{equation}
The linear conservation pairs are included for two reasons: (i) they link the weak-entropy loss to the plain weak residual, and (ii) they permit sampling from the (finite) support rather than the continuum of $c$-values; see \cite[Proposition 2.5]{zou2015entropy}, for related observations.

\subsection{Control of the weak residual}
The following proposition makes precise how including the linear entropies ensures that the weak-entropy loss controls the squared weak residual measured under the same sampling.

\begin{proposition}[Weak-entropy loss dominance]
\label{lem:wEnt-dominates-weak}
Assume that the finite entropy set \(\mathcal K\) contains the two linear entropy pairs
\[
(\eta_+,q_+)=(u,f(u)),
\qquad
(\eta_-,q_-)=(-u,-f(u)).
\]
Let \(\mu_{\mathcal K}\) be the sampling measure over \(\mathcal K\), and assume that
there exists \(p_{\mathcal K}>0\) such that
\[
\mu_{\mathcal K}(\{\eta_+\})\ge p_{\mathcal K},
\qquad
\mu_{\mathcal K}(\{\eta_-\})\ge p_{\mathcal K}.
\]
\aekedit{Let \(\mu_+\) be a sampling measure over a family or a finite set of nonnegative test functions \(\Phi_R^+\).}
Define the weak-entropy loss by
\[
\mathcal L_{\mathrm{wEnt}}(\theta)
:=
\mathbb E_{u_0\sim\mathcal U_0}
\mathbb E_{\varphi\sim\mu_+}
\mathbb E_{\eta\sim\mu_{\mathcal K}}
\left[
\bigl(
-\mathcal E_\eta[u_\theta;\varphi]
\bigr)_+^2
\right].
\]
Now define the signed weak-test distribution by drawing two independent
nonnegative tests
\[
\varphi^+,\varphi^- \sim \mu_+
\]
and setting
\[
\psi:=\varphi^+-\varphi^-.
\]
The corresponding weak loss is
\[
\mathcal L_{\mathrm{wk}}^{\mathrm{diff}}(\theta)
:=
\mathbb E_{u_0\sim\mathcal U_0}
\mathbb E_{\varphi^+,\varphi^-\sim\mu_+}
\left[
\mathcal R[u_\theta;\varphi^+-\varphi^-]^2
\right].
\]
Then
\[
\mathcal L_{\mathrm{wk}}^{\mathrm{diff}}(\theta)
\le
\frac{4}{p_{\mathcal K}}
\mathcal L_{\mathrm{wEnt}}(\theta).
\]
In particular, if \(\mathcal K\) is sampled uniformly and contains \(L\) Kružkov
entropies plus the two linear entropies, then \(p_{\mathcal K}=1/(L+2)\), and
\[
\mathcal L_{\mathrm{wk}}^{\mathrm{diff}}(\theta)
\le
4(L+2)\,
\mathcal L_{\mathrm{wEnt}}(\theta).
\]
\end{proposition}

\begin{proof}
For every nonnegative test function \(\varphi\in\Phi_R^+\), the two linear
entropy pairs satisfy
\[
\mathcal E_{\eta_+}[u_\theta;\varphi]
=
\mathcal R[u_\theta;\varphi],
\qquad
\mathcal E_{\eta_-}[u_\theta;\varphi]
=
-\mathcal R[u_\theta;\varphi].
\]
The elementary identity
\begin{equation}\label{eq:elem_identity}
r^2 = \big((-r)_+\big)^2 + \big((r)_+\big)^2
\qquad\text{for all }r\in\mathbb{R},
\end{equation}
applied with $r=\mathcal R[u_\theta;\varphi]$, yields pointwise in \((u_0,\varphi)\),
\[
\mathcal R[u_\theta;\varphi]^2
=
\bigl(
-\mathcal E_{\eta_+}[u_\theta;\varphi]
\bigr)_+^2
+
\bigl(
-\mathcal E_{\eta_-}[u_\theta;\varphi]
\bigr)_+^2 .
\]
Since the entropy sampling measure assigns mass at least \(p_{\mathcal K}\) to
each of \(\eta_+\) and \(\eta_-\), we have
\[
\mathbb E_{\eta\sim\mu_{\mathcal K}}
\left[
\bigl(
-\mathcal E_\eta[u_\theta;\varphi]
\bigr)_+^2
\right]
\ge
p_{\mathcal K}
\mathcal R[u_\theta;\varphi]^2 .
\]
Equivalently,
\[
\mathcal R[u_\theta;\varphi]^2
\le
\frac{1}{p_{\mathcal K}}
\mathbb E_{\eta\sim\mu_{\mathcal K}}
\left[
\bigl(
-\mathcal E_\eta[u_\theta;\varphi]
\bigr)_+^2
\right].
\]
Taking expectations over \(u_0\sim\mathcal U_0\) and
\(\varphi\sim\mu_+\) gives
\[
\mathbb E_{u_0\sim\mathcal U_0}
\mathbb E_{\varphi\sim\mu_+}
\left[
\mathcal R[u_\theta;\varphi]^2
\right]
\le
\frac{1}{p_{\mathcal K}}
\mathcal L_{\mathrm{wEnt}}(\theta).
\]
Now take a signed weak test of the form
\[
\psi=\varphi^+-\varphi^-,
\qquad
\varphi^+,\varphi^-\sim\mu_+.
\]
By linearity of the weak residual in the test function,
\[
\mathcal R[u_\theta;\psi]
=
\mathcal R[u_\theta;\varphi^+]
-
\mathcal R[u_\theta;\varphi^-].
\]
Hence, \aekedit{using the fact that $(a-b)^2 \leq 2a^2 + 2b^2, \forall a,b$},
\[
\mathcal R[u_\theta;\psi]^2
\le
2\mathcal R[u_\theta;\varphi^+]^2
+
2\mathcal R[u_\theta;\varphi^-]^2 .
\]
Taking expectations over \(u_0,\varphi^+,\varphi^-\) yields
\[
\mathcal L_{\mathrm{wk}}^{\mathrm{diff}}(\theta)
\le
2
\mathbb E_{u_0\sim\mathcal U_0}
\mathbb E_{\varphi^+\sim\mu_+}
\left[
\mathcal R[u_\theta;\varphi^+]^2
\right]
+
2
\mathbb E_{u_0\sim\mathcal U_0}
\mathbb E_{\varphi^-\sim\mu_+}
\left[
\mathcal R[u_\theta;\varphi^-]^2
\right].
\]
Since \(\varphi^+\) and \(\varphi^-\) have the same distribution \(\mu_+\), this becomes
\[
\mathcal L_{\mathrm{wk}}^{\mathrm{diff}}(\theta)
\le
4
\mathbb E_{u_0\sim\mathcal U_0}
\mathbb E_{\varphi\sim\mu_+}
\left[
\mathcal R[u_\theta;\varphi]^2
\right].
\]
Using the previous bound, we obtain
\[
\mathcal L_{\mathrm{wk}}^{\mathrm{diff}}(\theta)
\le
\frac{4}{p_{\mathcal K}}
\mathcal L_{\mathrm{wEnt}}(\theta).
\]
This proves the claim.
\end{proof}

\begin{remark}
Proposition~\ref{lem:wEnt-dominates-weak} shows that driving the weak-entropy loss to zero forces the squared weak residual to vanish under the same sampling scheme. Crucially, because the weak-entropy loss is one-sided it also discourages non-entropic violations even when the weak residual alone would not distinguish admissible from non-admissible weak solutions.
\end{remark}

\section{Theoretical guarantees: approximation and convergence}
\label{sec:theory} 
We combine approximation-theoretic arguments with stability properties of finite-volume schemes to establish the existence of neural numerical fluxes whose induced solutions achieve arbitrarily small weak-entropy loss. Conversely, we show in Section~\ref{subsec:selection} that a weak-entropy residual vanishing on refined banks of tests and entropies forces the rollouts to converge to the entropy solution.

\subsection{Notation and assumptions}

Let $I := [0,u_{\max}]
\subset \mathbb{R}$ be a fixed bounded interval as earlier.
We consider a sequence of uniform finite-volume discretizations indexed by $N\in\mathbb{N}^*$, with spatial mesh size $\Delta x_N \to 0$ and time step
\[
\Delta t_N := \alpha\,\Delta x_N,
\]
where $\alpha>0$ satisfies the CFL condition
\[
\frac{1}{\alpha} \;\ge\; \sup_{u\in I} |f'(u)|.
\]

\aekedit{
\paragraph{Norm conventions.}
We use $\ell^p$ norms for discrete grid sequences and $L^p$ norms for their piecewise-constant spatial or space-time reconstructions. In particular, the $\ell^\infty$ norm of the represented grid values equals the $L^\infty$ norm of the corresponding reconstruction. For a piecewise-constant spatial reconstruction $v_N(x)=v_j$ on $C_j$, we have 
$
\|v_N\|_{L^1(\mathbb R)}
=
\Delta x_N\|v\|_{\ell^1},
$
whenever the quantities are finite.
For numerical fluxes, $\|\cdot\|_\infty$ denotes the uniform norm on $I^2$.
}


\paragraph{Numerical flux class.}
We denote by $\mathcal F$ the class of numerical fluxes
\[
\mathcal F := \bigl\{F:I\times I \to \mathbb{R}\;\big|\;F \text{ is Lipschitz continuous}\bigr\}.
\]
The reference Lax--Friedrichs flux belongs to $\mathcal F$ and is consistent, i.e. $F(u,u)=f(u)$ for all $u\in I$. Consistency is not imposed on learned fluxes; two-point neural fluxes with Lipschitz activations belong to $\mathcal F$.
All norms on $\mathcal F$ are taken with respect to the uniform norm
\[
\|F\|_\infty := \sup_{(u_L,u_R)\in I^2} |F(u_L,u_R)|.
\]


\paragraph{One-step finite-volume update.}
For a numerical flux $F$ and a discrete state $u=(u_j)_{j\in\mathbb{Z}}\in I^{\mathbb{Z}}$, define the one-step update operator
\[
h_N(u,F)_j
:= u_j + \frac{\Delta t_N}{\Delta x_N}
\bigl(F(u_{j-1},u_j) - F(u_j,u_{j+1})\bigr),
\qquad j\in\mathbb{Z}.
\]

\paragraph{Discrete solution operator.}
Let $u_0\in L^\infty(\mathbb R;I)\cap BV(\mathbb R)$ be initial data and let $u^{0,N}$ denote its cell-average discretization on the mesh $\Delta x_N$.
We define the discrete solution operator
\[
H_N(F):\; u_0 \longmapsto u^{N,F},
\]
where $u^{N,F}=(u^{n,N,F})_{n=0}^{N_T}$ is generated recursively by
\[
u^{n+1,N,F} := P_I\bigl(h_N(u^{n,N,F},F)\bigr),
\qquad
P_I(v)_j := \min\{\max\{v_j,0\},u_{\max}\},
\qquad
N_T := \Big\lceil \frac{T}{\Delta t_N} \Big\rceil,
\]
i.e.\ the projected update~\eqref{eq:nfvm-clipped-update}. For $F_{\mathrm{LxF}}$ under the CFL condition the projection is never active (see the proof of Lemma~\ref{lem:L1-stability}), so $H_N(F_{\mathrm{LxF}})$ is the classical scheme. We also write $H_N(F)(u_0)$ for the piecewise-constant space-time function equal to $u^{n,N,F}_j$ on $[x_{j-1/2},x_{j+1/2})\times[t^n,t^{n+1})$.

Remark that the defined projection is 1-Lipschitz in \(\ell^\infty\), namely
\[
\|P_I(v)-P_I(w)\|_{\ell^\infty}
\le
\|v-w\|_{\ell^\infty}.
\]
Since $P_I$ acts cell by cell, it is also $1$-Lipschitz pointwise, $|P_I(v)_j-P_I(w)_j|\le|v_j-w_j|$.
Consequently, the stability estimates used below (in $\ell^\infty$ and in local $\ell^1$) remain valid for the projected
rollout with the same constants. Therefore, the stability-based approximation and finite-sample arguments (Theorems ~\ref{thm:wEnt-approx} and~\ref{thm:wEnt-sample-complexity}) extend to the projected rollout used in the implementation.

\begin{assumption}[Regularity and bounds]\label{ass:regularity}
Fix an integer $n\ge 1$. We assume:
\begin{itemize}
\item $f\in W^{n,\infty}(I)$, where $I=[0,u_{\max}]$;
\item $u_0\in L^\infty(\mathbb R;I)\cap BV(\mathbb R)$ with uniformly bounded variation;
\item Test functions $\varphi\in\Phi_R$ satisfy $\|\varphi\|_\Phi\le R$, where $\|\cdot\|_\Phi$ is the norm~\eqref{eq:test-norm} with the convention $\|\varphi\|_{W^{1,1}}:=\|\varphi\|_{L^1}+\|\partial_t\varphi\|_{L^1}+\|\partial_x\varphi\|_{L^1}$; in particular $\|\partial_t\varphi\|_\infty$, $\|\partial_x\varphi\|_\infty$, $\|\partial_t\varphi\|_{L^1}+\|\partial_x\varphi\|_{L^1}$ and $\|\varphi(\cdot,0)\|_{L^1(\mathbb{R})}$ are at most $R$;
\item The test functions used in the loss are supported in $D\times[0,T)$, where $D:=[-A,A]$ for some $A>0$ (in the experiments the spatial domain is bounded).
\end{itemize}
\end{assumption}

\paragraph{Reference flux.}
We denote by $F_{\mathrm{LxF}}\in\mathcal F$ the Lax--Friedrichs flux
\[
F_{\mathrm{LxF}}(u_L,u_R)
=
\tfrac12\bigl(f(u_L)+f(u_R)\bigr)
- \frac{\Delta x_N}{2\Delta t_N}(u_R-u_L),
\]
which is monotone, consistent, and whose associated finite-volume scheme converges to the entropy solution under standard assumptions.
Also, since $f\in W^{n,\infty}(I)$ then
$
F_{\mathrm{LxF}}\in W^{n,\infty}(I^2).
$
Indeed, derivatives of $F_{\mathrm{LxF}}$ with respect to $u_L$ and $u_R$ are inherited from the corresponding derivatives of $f$, while mixed derivatives vanish. After an affine rescaling from $I^2$ to $[0,1]^2$ and normalization by its $W^{n,\infty}$ norm, $F_{\mathrm{LxF}}$ belongs to the Sobolev unit ball used in the ReLU approximation theorem of Yarotsky~\cite[Theorem 1]{yarotsky2017errorboundsapproximationsdeep}.


\subsection{Stability of the discrete solution operator}

The following stability estimates quantify the sensitivity of the finite-volume solution with respect to perturbations of the numerical flux.

\begin{lemma}[Stability of one-step update, from ~\cite{Baba2026SupervisedAU}]
For any numerical fluxes $F,G\in\mathcal F$ and any $u\in I^{\mathbb{Z}}$,
\[
\|h_N(u,F)-h_N(u,G)\|_{\ell^\infty}
\;\le\;
\frac{2\Delta t_N}{\Delta x_N}\,\|F-G\|_\infty.
\]
\end{lemma}

\begin{lemma}[Stability of the solution operator~\cite{Baba2026SupervisedAU}]\label{lem:bound-HN}
Let $F\in\mathcal F$ with Lipschitz constant $M_F > 0$. Then for all $N\in\mathbb{N}^*$, all $G\in\mathcal F$, and all admissible $u_0$,
\[
\|H_N(F)(u_0)-H_N(G)(u_0)\|_{\ell^\infty}
\le
\frac{\|F-G\|_\infty}{M_F}
\left[
\left(1+\frac{2\Delta t_N}{\Delta x_N}M_F\right)^{N_T}-1
\right].
\]
\end{lemma}

\noindent
The amplification factor in Lemma~\ref{lem:bound-HN} is exponential in the number of time steps $N_T$. Since the weak-entropy loss only requires $L^1$ control of the rollout on the support of the tests, we use instead the $L^1$-contraction of the Lax--Friedrichs scheme, which gives a factor that is only polynomial in $N_T$.

\begin{lemma}[Local $L^1$ stability around Lax--Friedrichs]\label{lem:L1-stability}
Let $G:I\times I\to\mathbb R$ be any function with $\|G-F_{\mathrm{LxF}}\|_\infty\le\epsilon_0$, and let $H_N(G)$ denote its projected rollout. Then for every $u_0$ with values in $I$,
\[
\bigl\|H_N(G)(u_0)-H_N(F_{\mathrm{LxF}})(u_0)\bigr\|_{L^1(D\times(0,T))}
\le
\frac{\ell_{N,A}\,(T+\Delta t_N)^2}{\Delta x_N}\,\epsilon_0,
\qquad
\ell_{N,A}:=2A+\frac{2(T+\Delta t_N)}{\alpha}+5\Delta x_N .
\]
\end{lemma}

\begin{proof}
See Appendix~\ref{proof:L1-stability}.
\end{proof}

\subsection{Main Approximation Result}

\begin{theorem}[Weak-entropy loss approximation]
\label{thm:wEnt-approx}
For any $\epsilon>0$, $R>0$, and $N\in\mathbb N^*$, there exists a class of neural networks $\Theta_{\epsilon,N}$ with depth at most
\[
\mathcal O\!\left(
\log\!\left(\frac1\epsilon\right)
+
\log\!\left(\frac1{\Delta x_N}\right)
+
\log(1+R)
\right),
\]
with constants depending on $f$, $\alpha$, $T$ and $A$, such that
\[
\inf_{\theta\in\Theta_{\epsilon,N}}
\mathcal L_{\mathrm{wEnt}}(F_\theta)
\le
\epsilon
+
\mathcal L_{\mathrm{wEnt}}(F_{\mathrm{LxF}}).
\]
\end{theorem}

\begin{proof}
See Appendix~\ref{proof:wEnt-approx}.
\end{proof}


\aeedit{

\begin{remark}[Network complexity and piecewise-linear fluxes] \label{rem:size}
Theorem~\ref{thm:wEnt-approx} is an existence result and does not guarantee that training finds the approximating network. 
The ReLU approximation theorem used in the proof also gives a network-size upper bound of order
\[
\mathcal O\!\left(
\epsilon_0^{-2/n}
(1+\log(1/\epsilon_0))
\right),
\]
where $\epsilon_0$ is the required uniform approximation tolerance for the numerical flux.
For fixed test-function bounds and sufficiently fine meshes, $\epsilon_0$ is of order $\epsilon\Delta x_N$.

For a piecewise-linear physical flux $f$ with finitely many breakpoints, a stronger observation holds: $f$ can be represented exactly by a fixed-size ReLU network. Since
\[
F_{\mathrm{LxF}}(a,b)
=\frac{f(a)+f(b)}{2}
-\frac{b-a}{2\alpha},
\]
the Lax--Friedrichs flux also admits an exact fixed-size ReLU representation.
Consequently, the general approximation-size bound is not sharp for these fluxes.
\end{remark}
}

\subsection{Convergence of the weak-entropy loss}

The Lax--Friedrichs scheme is monotone and consistent, hence for $N\to\infty$ the discrete solution $H_N(F_{\mathrm{LxF}})(u_0)$ converges (in $L^1$ on compact sets) to the entropy solution $H^*(u_0)$; consequently each entropy residual $\mathcal E_\eta[H_N(F_{\mathrm{LxF}}); \varphi]$ tends to $\mathcal E_\eta[H^*;\varphi]\ge0$ and the one-sided penalty tends to zero. This result is formulated below.

\begin{lemma}[Convergence of Lax--Friedrichs weak-entropy loss]
\label{lem:LxF-wEnt-converge-detailed}
Let $F_{\mathrm{LxF}}$ be the Lax--Friedrichs flux and $H_N:=H_N(F_{\mathrm{LxF}})$ its solution operator on the mesh with index $N$.  
Let $\mathcal K$ be a finite entropy set (Kružkov entropies together with the two linear entropies $\eta_+(u)=u$, $\eta_-(u)=-u$). 
Recall that test functions are supported in $D\times[0,T)$, where $D:=[-A,A]$ for some $A>0$.
Assume:
\begin{enumerate}
  \item (Scheme convergence) For every initial datum $u_0\in\mathcal U_0$ ($H_N:=H_N(F_{\mathrm{LxF}})$) we have
  \[
    \|H_N(u_0)-H^*(u_0)\|_{L^1(D\times(0,T))}\xrightarrow[N\to\infty]{}0,
  \]
  where $H^*(u_0)$ is the entropy solution (this follows from monotonicity, consistency and the CFL condition; see \cite{Sanders1983,CrandallMajda1980}). 
  \item (Lipschitz / boundedness) For each $\eta\in\mathcal K$ the entropy $\eta$ and its companion flux $q$ are Lipschitz on $[0,u_{\max}]$ with constants $L_\eta,L_q$, and are uniformly bounded on $[0,u_{\max}]$ by $\|\eta\|_\infty,\|q\|_\infty$.
  \item Test functions satisfy $\varphi\in\Phi_R^+$ with $\|\varphi\|_\Phi\le R$ and the space--time domain has finite measure $|D|T<\infty$.
\end{enumerate}
Then
\[
\mathcal L_{\mathrm{wEnt}}(F_{\mathrm{LxF}})\;=\;\mathbb E_{\eta\in\mathcal K}\,\mathbb E_{u_0,\varphi}\big[(-\mathcal E_\eta[H_N(u_0);\varphi])_+^2\big]\xrightarrow[N\to\infty]{}0,
\]
\end{lemma}

\begin{proof}
    See Appendix~\ref{proof:LxF-wEnt-converge-detailed}.
\end{proof}
\subsection{Corollary}

\begin{corollary}
\label{cor:wEnt-arbitrary-precision}
For all $\epsilon > 0$ and $R > 0$, there exists $N \in \mathbb{N}$ such that for a neural network of depth at most
\[
O\left(\log\left(\frac{1}{\epsilon}\right) + \log\left(\frac{1}{\Delta x_N}\right) + \log(1+R)\right),
\]
we have
\[
\inf_{\theta\in\Theta_{\epsilon,N}}
\mathcal L_{\mathrm{wEnt}}(F_\theta) \leq \epsilon.
\]
\end{corollary}

\begin{proof}
By Lemma~\ref{lem:LxF-wEnt-converge-detailed}, choose $N$ such that $\mathcal{L}_{\mathrm{wEnt}}(F_{\text{LxF}}) \leq \epsilon/2$. Then by Theorem~\ref{thm:wEnt-approx}, with the same $N$, we have:
\[
\inf_{\theta\in\Theta_{\epsilon,N}}
\mathcal L_{\mathrm{wEnt}}(F_\theta)
\leq \frac{\epsilon}{2} + \mathcal{L}_{\mathrm{wEnt}}(F_{\text{LxF}}) \leq \epsilon.
\]
\qed
\end{proof}


\subsection{Empirical Approximation}



For fixed
$R>0$ and $N\in\mathbb N$, define the loss class
\[
\mathcal M_{R,N}
:=
\left\{
u_0 \mapsto m_{R,N}^{\mathrm{wEnt}}(F_\theta,u_0)
\;:\;
\theta\in\Theta
\right\},
\]
where
\[
m_{R,N}^{\mathrm{wEnt}}(F_\theta,u_0)
:=
\mathbb E_{\varphi\sim\Phi_R^+}\mathbb E_{\eta\sim\mathcal K}
\bigl(-\mathcal E_\eta[H_N(F_\theta)(u_0);\varphi]\bigr)_+^2 .
\]
For $\alpha>0$, let
\[
\mathcal N_\infty(\alpha,\mathcal M_{R,N})
\]
denote the covering number of $\mathcal M_{R,N}$ with respect to the supremum norm on
$\operatorname{supp}\mathcal U_0$.

Let
\[
\mathcal L_{\mathrm{wEnt}}(F_\theta)
=
\mathbb E_{u_0\sim\mathcal U_0}
m_{R,N}^{\mathrm{wEnt}}(F_\theta,u_0),
\qquad
\widehat{\mathcal L}_{\mathrm{wEnt}}^{\,n_s}(F_\theta)
=
\frac1{n_s}\sum_{i=1}^{n_s}
m_{R,N}^{\mathrm{wEnt}}(F_\theta,u_0^i),
\]
where $u_0^1,\dots,u_0^{n_s}$ are i.i.d. samples from a finite set $\mathcal U_0$.

\begin{theorem}[Sample complexity via uniform convergence]
\label{thm:wEnt-sample-complexity}
Fix $N\in\mathbb N$, $R>0$, $\varepsilon>0$, and $\delta\in(0,1)$.
Assume that \(\mathcal U_0\) has finite support, with
\[
M_0:=|\operatorname{supp}\mathcal U_0|<\infty,
\]
and that the rollouts generated by the flux class remain in the admissible interval \(I\) on the finite time horizon.
Then there exists \(B<\infty\) such that
\[
0\le m_{R,N}^{\mathrm{wEnt}}(F_\theta,u_0)\le B^2,
\qquad
\text{for all }\theta\in\Theta,\;
u_0\in\operatorname{supp}\mathcal U_0,
\]
and 
\[
\mathcal N_\infty(\varepsilon/8,\mathcal M_{R,N})<\infty.
\]
Let $\widehat\theta_{\mathrm{wEnt}}^{\,n_s}$ be an exact empirical minimizer over $\Theta$.
If
\[
n_s
\ge
\frac{8B^4}{\varepsilon^2}
\log\!\left(
\frac{2\mathcal N_\infty(\varepsilon/8,\mathcal M_{R,N})}{\delta}
\right),
\]
then, with probability at least $1-\delta$,
\[
\mathcal L_{\mathrm{wEnt}}
(F_{\widehat\theta_{\mathrm{wEnt}}^{\,n_s}})
\le
\inf_{\theta\in\Theta}
\mathcal L_{\mathrm{wEnt}}(F_\theta)
+\varepsilon .
\]
\end{theorem}

\begin{proof}
    See Appendix~\ref{proof:wEnt-sample-complexity}
\end{proof}

\noindent
\begin{remark}
Since the empirical initial data distribution is supported on a finite set, the covering-number assumption is automatically satisfied once the per-sample loss is uniformly bounded. Indeed, suppose
\[
M_0 := |\operatorname{supp}\mathcal U_0| < \infty
\]
and
\[
0\le m_{R,N}^{\mathrm{wEnt}}(F_\theta,u_0)\le B^2
\qquad
\text{for all }\theta\in\Theta,\;u_0\in\operatorname{supp}\mathcal U_0 .
\]
Then each element of \(\mathcal M_{R,N}\) can be identified with a vector in
\[
[0,B^2]^{M_0}.
\]
Therefore, for every \(\alpha>0\),
\[
\mathcal N_\infty(\alpha,\mathcal M_{R,N})
\le
\left(
\left\lceil \frac{B^2}{\alpha}\right\rceil+1
\right)^{M_0}.
\]
In particular, taking \(\alpha=\varepsilon/8\) gives
\[
\mathcal N_\infty(\varepsilon/8,\mathcal M_{R,N})
\le
\left(
\left\lceil \frac{8B^2}{\varepsilon}\right\rceil+1
\right)^{M_0}.
\]

\aeedit{
The covering-number bound grows exponentially with $M_0$.
Consequently, the sufficient sample-size bound in
Theorem~\ref{thm:wEnt-sample-complexity} scales linearly
with $M_0$ for fixed accuracy and confidence parameters.
In our experiments the natural choice of $\mathcal U_0$ is the empirical law of the 512 training trajectories, so the result
concerns resampling from that finite empirical distribution. It does not control the optimization error of Adam or generalization to the underlying continuous distribution of Riemann initial data.  A population result for continuous distributions requires a covering argument over the parameter space and is left for future work.

}
\end{remark}


\begin{corollary}[Finite-sample weak-entropy approximation]
\label{cor:finite-sample-wEnt}
For every $\epsilon>0$, $R>0$, and $\delta\in(0,1)$, there exist a mesh index
$N\in\mathbb N$, a neural-flux class $\Theta_{\epsilon,N}$ whose rollouts remain in \(I\), and a sample size
$n_s\in\mathbb N$ such that the following holds.

The class $\Theta_{\epsilon,N}$ consists of neural fluxes of depth at most
\[
\mathcal O\!\left(
\log(1+R)
+
\log\!\left(\frac1\epsilon\right)
+
\log\!\left(\frac1{\Delta x_N}\right)
\right),
\]
and if
\[
\hat\theta_{\mathrm{wEnt}}^{\,n_s}
\in
\arg\min_{\theta\in\Theta_{\epsilon,N}}
\hat{\mathcal L}_{\mathrm{wEnt}}^{\,n_s}(F_\theta),
\]
then, with probability at least $1-\delta$ over the draw of the $n_s$ initial samples,
\[
\mathcal L_{\mathrm{wEnt}}
\bigl(F_{\hat\theta_{\mathrm{wEnt}}^{\,n_s}}\bigr)
\le
\epsilon .
\]
\end{corollary}

\begin{proof}
Fix $\epsilon>0$, $R>0$, and $\delta\in(0,1)$.

By Lemma~\ref{lem:LxF-wEnt-converge-detailed}, choose $N$ large enough that
\[
\mathcal L_{\mathrm{wEnt}}(F_{\mathrm{LxF}})
\le
\frac{\epsilon}{4}.
\]
Then apply Theorem~\ref{thm:wEnt-approx} with $\epsilon/4$:
There exists a neural flux whose depth is at most
\[
\mathcal O\!\left(
\log(1+R)
+
\log\!\left(\frac1\epsilon\right)
+
\log\!\left(\frac1{\Delta x_N}\right)
\right)
\]
and whose weak-entropy loss is at most
\[
\frac{\epsilon}{4}
+
\mathcal L_{\mathrm{wEnt}}(F_{\mathrm{LxF}})
\le
\frac{\epsilon}{2}.
\]



Choose a neural-flux class $\Theta_{\epsilon,N}$ of the above depth 
that contains this approximating network and evaluate the loss on the projected rollouts.  Then
\[
\inf_{\theta\in\Theta_{\epsilon,N}}
\mathcal L_{\mathrm{wEnt}}(F_\theta)
\le
\frac{\epsilon}{2}.
\]

Now apply Theorem~\ref{thm:wEnt-sample-complexity} to the class $\Theta_{\epsilon,N}$
with target excess $\varepsilon=\epsilon/2$. Thus, for a sufficiently large sample size
$n_s$, with probability at least $1-\delta$,
\[
\mathcal L_{\mathrm{wEnt}}
\bigl(F_{\hat\theta_{\mathrm{wEnt}}^{\,n_s}}\bigr)
\le
\inf_{\theta\in\Theta_{\epsilon,N}}
\mathcal L_{\mathrm{wEnt}}(F_\theta)
+
\frac{\epsilon}{2}.
\]
Combining the last two inequalities gives
\[
\mathcal L_{\mathrm{wEnt}}
\bigl(F_{\hat\theta_{\mathrm{wEnt}}^{\,n_s}}\bigr)
\le
\frac{\epsilon}{2}
+
\frac{\epsilon}{2}
=
\epsilon .
\]

\end{proof}

\subsection{From vanishing loss to the entropy solution}
\label{subsec:selection}

The results above show that the weak-entropy loss can be made small. We now address the converse question: does a small weak-entropy loss force the rollout towards the entropy solution? 
We first recall that the weak loss alone cannot do this. The following example is classical: Roe's scheme without entropy fix preserves stationary transonic expansion shocks exactly~\cite{HartenHyman1983,leveque}. 

\begin{proposition}[Exact non-entropic minimizers of the weak loss]
\label{prop:weak-blind}
Let $f(u)=u(1-u)$ on $I=[0,1]$, $u_0=0.8\,\mathbf 1_{\{x<0\}}+0.2\,\mathbf 1_{\{x>0\}}$, and consider meshes translated so that $x=0$ is a cell interface (e.g.\ $x_{j+1/2}=j\Delta x_N$). Let $F_{\mathrm{Roe}}(a,b):=\tfrac12(f(a)+f(b))-\tfrac12|1-a-b|\,(b-a)$ be the Roe flux~\cite{roeflux,leveque}. It is consistent and Lipschitz on $I^2$. Then for every $N$:
\begin{enumerate}
\item $H_N(F_{\mathrm{Roe}})(u_0)=u_0$ for all $t\in[0,T)$, and $\mathcal R[H_N(F_{\mathrm{Roe}})(u_0);\varphi]=0$ for every $\varphi\in C^1_c(\mathbb R\times[0,T))$. Hence, for training data consisting of this initial datum, $F_{\mathrm{Roe}}$ is a global minimizer of $\mathcal L_{\mathrm{wk}}$ and $\mathcal L^{\mathrm{diff}}_{\mathrm{wk}}$ (both vanish) for every test sampling.
\item For $c\in(0.2,0.8)$ and every nonnegative $\varphi\in C^1_c(\mathbb R\times[0,T))$
\footnote{$C^1_c$ being the function space of continuously differentiable functions with compact support.},
\[
\mathcal E_{\eta_c}[H_N(F_{\mathrm{Roe}})(u_0);\varphi]=-\bigl(2c(1-c)-0.32\bigr)\int_0^T\varphi(0,t)\,dt,
\]
which is negative whenever $\varphi(0,\cdot)\not\equiv0$; for $c\in[0,0.2]\cup[0.8,1]$ and for $\eta_+$ and $\eta_-$ the residual is $0$.
\item The entropy solution is the rarefaction fan of Appendix~\ref{appdx:entropy}, so $H_N(F_{\mathrm{Roe}})(u_0)$ does not converge to it.
\end{enumerate}
\end{proposition}

\begin{proof}
See Appendix~\ref{proof:weak-blind}.
\end{proof}

The second point above also shows that a \emph{fixed} finite bank can miss a violation: with levels $\{0.1,0.9\}$ the weak-entropy loss of this non-entropic rollout is exactly zero. A finite bank checks finitely many inequalities, which is why the following result requires banks that are refined in the limit.

Let $$\Phi^+:=\{\varphi\in C^1_c(\mathbb R\times[0,T)):\varphi\ge0\}$$ and 
\begin{equation}    
\label{eq:phi1}
\|\varphi\|_{\Phi,1}:=\|\partial_t\varphi\|_{L^1}+\|\partial_x\varphi\|_{L^1}+\|\varphi(\cdot,0)\|_{L^1(\mathbb R)}.
\end{equation}
\begin{definition}[Refining banks and bank residual]\label{def:banks}
A sequence of finite test banks $\Phi_N\subset\Phi^+$ and finite level sets of Kružkov entropy parameters $C_N\subset I$ is \emph{refining} if
\begin{enumerate}
\item[(B1)]\label{item:B1}$\Phi_N\subset\Phi_{N+1}$ and $C_N\subset C_{N+1}$;
\item[(B2)]\label{item:B2} the closure in $\|\cdot\|_{\Phi,1}$ of the convex cone generated by $\bigcup_N\Phi_N$ contains $\Phi^+$;
\item[(B3)]\label{item:B3} $\bigcup_N C_N$ is dense in $I$.
\end{enumerate}
With $\mathcal K_N:=\{\eta_c:c\in C_N\}\cup\{\eta_+,\eta_-\}$, the bank residual of $v\in L^\infty(\mathbb R\times(0,T);I)$ is
\[
\rho_N(v;u_0):=\max_{\varphi\in\Phi_N}\ \max_{\eta\in\mathcal K_N}\ \bigl(-\mathcal E_\eta[v;\varphi]\bigr)_+ ,
\]
\aekedit{where the dependence of the residual on $u_0$ is implicit through its definition.}
\end{definition}

If the training loss samples each pair $(\varphi,\eta)\in\Phi_N\times\mathcal K_N$ with probability at least $p_N>0$, then $\rho_N(v;u_0)^2\le\mathcal L^{u_0}_{\mathrm{wEnt}}/p_N$, where $\mathcal L^{u_0}_{\mathrm{wEnt}}$ is the loss restricted to the initial datum $u_0$; thus $\rho_N\to0$ whenever $\mathcal L^{u_0}_{\mathrm{wEnt}}/p_N\to0$.

The randomly resampled polynomial banks and fixed level sets used in Section~\ref{sec:experiments} do not satisfy (B1)-(B3). The goal of theorem~\ref{thm:entropy-selection} is to motivate the loss.


\begin{theorem}[Entropy selection]
\label{thm:entropy-selection}
Let $f:I\to\mathbb R$ be Lipschitz, $u_0\in L^\infty(\mathbb R;I)$, and let $(\Phi_N,C_N)$ be refining. Let $(v_N)\subset L^\infty(\mathbb R\times(0,T);I)$ be any sequence, for instance projected rollouts $v_N=H_N(F_{\theta_N})(u_0)$ of arbitrary neural fluxes on arbitrary meshes,  such that
\[
\rho_N(v_N;u_0)\xrightarrow[N\to\infty]{}0 .
\]
Then $v_N\to H^*(u_0)$ in $L^p_{\mathrm{loc}}(\mathbb R\times[0,T))$ for every $p\in[1,\infty)$, where $H^*(u_0)$ is the entropy solution.
\end{theorem}



\begin{proof}
See Appendix~\ref{proof:entropy-selection}.
\end{proof}

The convergence mechanism is classical: the proof follows the measure-valued and entropy-process route of DiPerna~\cite{DiPerna1985}, Szepessy~\cite{Szepessy1989} and Eymard, Gallou\"et and Herbin~\cite{EymardGallouetHerbin1995,ChainaisHillairet1999}; see also Coquel and LeFloch~\cite{CoquelLeFloch1993} for entropy-consistent schemes. What differs here is where the entropy information comes from. In those works it is supplied by a discrete entropy inequality built into the scheme; here it enters only through the training residual. Consequently Theorem~\ref{thm:entropy-selection} requires no structural property of the learned flux (no monotonicity, consistency, conservation or BV bound), only the $L^\infty$ bound supplied by the projection and vanishing bank residuals.

\aeedit{
\begin{corollary}[Consistency of entropy training]
\label{cor:consistency}

\noindent
Let the initial-data distribution have finite support $\{\bar u^1,\dots,\bar u^{M_0}\}$ and set $\mu_{\min}:=\min_i\mathbb P(u_0=\bar u^i)>0$.
Let $(\Phi_k,C_k)_{k\ge1}$ be refining banks with $\Phi_k\subset\Phi_1^+$ and $\operatorname{supp}\varphi\subset[-A_k,A_k]\times[0,T)$ for $\varphi\in\Phi_k$. At stage $k$, let the weak-entropy loss $\mathcal L^{(k)}_{\mathrm{wEnt}}$ sample $(\varphi,\eta)$ uniformly from $\Phi_k\times\mathcal K_k$, so that each pair has probability $p_k:=\bigl(|\Phi_k|\,(|C_k|+2)\bigr)^{-1}$. Let $\delta_k\in(0,1)$ with $\sum_k\delta_k<\infty$ and set $\epsilon_k:=\mu_{\min}p_k/k$. For each $k$, let $N_k$, $\Theta_k$ and $n_k$ be given by Corollary~\ref{cor:finite-sample-wEnt} with $(\epsilon,R,\delta)=(\epsilon_k,1,\delta_k)$ and $D=[-A_k,A_k]$, and let $\widehat\theta_k$ be an exact empirical minimizer over $\Theta_k$ computed from $n_k$ i.i.d.\ samples. Then, almost surely, for every $u_0\in\operatorname{supp}\mathcal U_0$,
\[
H_{N_k}(F_{\widehat\theta_k})(u_0)\longrightarrow H^*(u_0)\quad\text{in }L^p_{\mathrm{loc}}(\mathbb R\times[0,T))\text{ for every }p\in[1,\infty).
\]
\end{corollary}

\begin{proof}
By Corollary~\ref{cor:finite-sample-wEnt}, $\mathbb P\bigl(\mathcal L^{(k)}_{\mathrm{wEnt}}(F_{\widehat\theta_k})>\epsilon_k\bigr)\le\delta_k$. Since $\sum_k\delta_k<\infty$, the Borel--Cantelli lemma gives, almost surely, an index $k_0$ such that $\mathcal L^{(k)}_{\mathrm{wEnt}}(F_{\widehat\theta_k})\le\epsilon_k$ for all $k\ge k_0$. For such $k$ and every $u_0\in\operatorname{supp}\mathcal U_0 = \{\bar u^1,\dots,\bar u^{M_0}\}$, nonnegativity of the per-datum losses gives $\mu_{\min}\mathcal L^{(k),u_0}_{\mathrm{wEnt}}\le\mathcal L^{(k)}_{\mathrm{wEnt}}\le\epsilon_k$, and uniform sampling gives
\[
\rho_k\bigl(H_{N_k}(F_{\widehat\theta_k})(u_0);u_0\bigr)^2\le\frac{\mathcal L^{(k),u_0}_{\mathrm{wEnt}}}{p_k}\le\frac{\epsilon_k}{\mu_{\min}p_k}=\frac1k\longrightarrow0 .
\]
The rollouts take values in $I$ by the projection, so Theorem~\ref{thm:entropy-selection} applies.
\end{proof}

Corollary~\ref{cor:consistency} is for exact empirical minimizers trained on refined banks, it does not apply to the fixed, resampled banks and the Adam training used in Section~\ref{sec:experiments}.

\subsection{Relation to the implementation}
\label{subsec:theory-vs-implementation}

The results of this section are stated for one-step schemes with a two-point ReLU flux, space-time test functions, the whole real line, and, for Theorem~\ref{thm:entropy-selection}, refining banks. The experiments use convolutional fluxes on wider stencils with several past time levels, SiLU activations, the per-time-step spatial residual~\eqref{eq:experimental-spatial-residual}, a bounded domain with prescribed boundary values, and fixed, randomly resampled banks. We record which results transfer.

\emph{Stencil and history.} A network with a wider stencil and several time levels reproduces any two-point network exactly by giving zero weight to the extra inputs; the resulting rollout is that of the two-point scheme, so Lemma~\ref{lem:L1-stability} applies unchanged. Hence the existence statements of Theorem~\ref{thm:wEnt-approx} and Corollaries~\ref{cor:wEnt-arbitrary-precision} and~\ref{cor:finite-sample-wEnt} transfer by inclusion to any wider-stencil class that is large enough to contain the constructed two-point network. Theorem~\ref{thm:wEnt-sample-complexity} holds for any flux class with bounded per-sample loss, and Theorem~\ref{thm:entropy-selection} holds for any sequence of rollouts with values in $I$; both are insensitive to the architecture.

\emph{Activation.} Let $s_k(x):=\mathrm{SiLU}(kx)/k$. Then $|s_k(x)-\max\{x,0\}|=|x|/(1+e^{k|x|})\le c/k$ with $c=\sup_{z\ge0}z/(1+e^z)<0.28$. Replacing every ReLU of a fixed network by $s_k$, which amounts to rescaling the incoming and outgoing weights of each SiLU unit by $k$ and $1/k$, changes its output uniformly on the bounded input set $I^2$ by $\mathcal O(1/k)$. Hence Theorem~\ref{thm:wEnt-approx} holds for SiLU networks with the same depth and width bounds, at the price of weights growing with $k$. Rates for smooth activations with controlled weights are available, e.g., for tanh networks~\cite{DeRyckLanthalerMishra2021}.

\emph{Loss discretization and domain.} The theorems concern the space-time functional~\eqref{eq:wEnt-loss} on $\mathbb R\times(0,T)$; training uses its semi-discrete, per-time-step counterpart~\eqref{eq:experimental-spatial-residual} on $[0,1]$ with prescribed boundary values. We do not analyze this discretization of the loss.

\emph{Banks, optimization and data.} The banks used in practice do not satisfy (B1)--(B3). The statistical results concern empirical minimizers, not the iterates produced by Adam. No result provides statistical transfer to initial data outside the support of the training distribution: the transfer from Riemann data to ten-segment data is an empirical finding.
}

\section{Experiments}
\label{sec:experiments}

We evaluate whether the proposed entropy neural finite-volume method
(EUNFV) improves the admissibility and stability of learned finite-volume
rollouts while preserving the accuracy and inference speed of neural solvers.
We compare EUNFV with supervised NFV, weak UNFV, and classical finite-volume
baselines on scalar LWR traffic conservation laws.  All methods are evaluated
against exact Lax--Hopf reference solutions on the same space-time grids.

\subsection{Experimental setup}

\paragraph{Equations and fluxes.}
All experiments solve
\[
  \partial_t u + \partial_x f(u)=0,
  \qquad (t,x)\in[0,T]\times[0,1],
\]
with final time $T=0.35$.  The benchmark uses five traffic fundamental
diagrams: Greenshields, triangular, skewed triangular, trapezoidal, and
Underwood.  The parameters are
\[
\begin{array}{@{}lll@{}}
\toprule
\text{Flux} & \text{definition} & \text{parameters}\\
\midrule
\text{Greenshields} &
  f(u)=v_{\max}u(1-u/u_{\max}) &
  u_{\max}=4,\ v_{\max}=1,\\
\text{Triangular} &
  f(u)=\min\{v_{\rm free}u,\,w(u_{\max}-u)\} &
  u_{\max}=1,\ v_{\rm free}=1,\ w=1,\\
\text{Skewed triangular} &
  f(u)=\min\{v_{\rm free}u,\,w(u_{\max}-u)\} &
  u_{\max}=1,\ v_{\rm free}=2,\ w=1,\\
\text{Trapezoidal} &
  f(u)=\min\{v_{\rm free}u,\,f_{\max},\,w(u_{\max}-u)\} &
  u_{\max}=1,\ v_{\rm free}=1,\ w=1,\\
\text{Underwood} &
  f(u)=v_{\rm free}u\exp(-u/u_{\rm scale}) &
  u_{\max}=1,\ v_{\rm free}=e/4,\ u_{\rm scale}=1.
\\
\bottomrule
\end{array}
\]
Densities are restricted to the physical interval $[0,u_{\max}]$, and both
classical and neural solvers evaluate fluxes on this admissible interval.

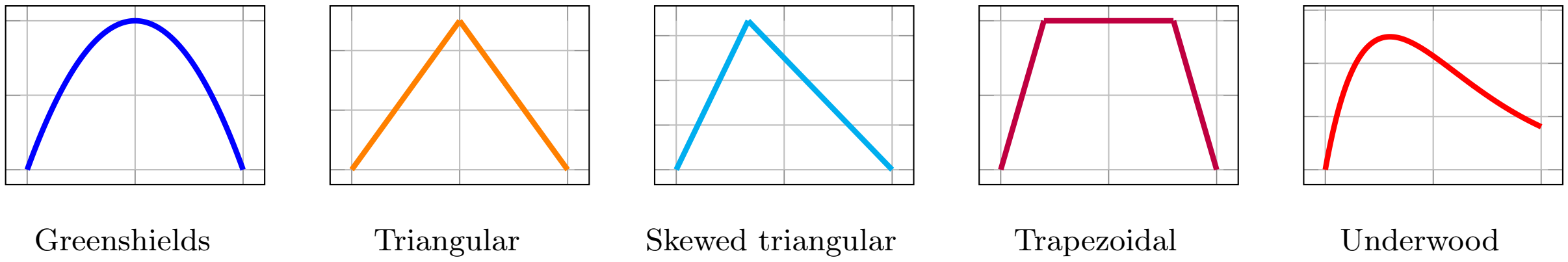
\begin{figure}[htb]
\centering
\begingroup
\setlength{\tabcolsep}{0pt}


\pgfplotsset{
    fluxaxis/.style={
        width=120pt,
        height=3.4cm,
        grid=major,
        xticklabels={},
        yticklabels={},
        samples=200,
        enlargelimits=.1,
    }
}

\begin{tabularx}{\textwidth}{CCCCC}


\begin{tikzpicture}
\begin{axis}[
    fluxaxis,
    domain=0:4,
]
    \addplot[ultra thick, smooth, color=blue] {x*(1 - x/4)};
\end{axis}
\end{tikzpicture}
&
\begin{tikzpicture}
\begin{axis}[
    fluxaxis,
    domain=0:1,
]
    \addplot[ultra thick, smooth, color=orange, domain=0:0.5] {x};
    \addplot[ultra thick, smooth, color=orange, domain=0.5:1, forget plot] {1 - x};
\end{axis}
\end{tikzpicture}
&
\begin{tikzpicture}
\begin{axis}[
    fluxaxis,
    domain=0:1,
]
    \addplot[ultra thick, smooth, color=cyan, domain=0:1/3] {2*x};
    \addplot[ultra thick, smooth, color=cyan, domain=1/3:1, forget plot] {1 - x};
\end{axis}
\end{tikzpicture}
&
\begin{tikzpicture}
\begin{axis}[
    fluxaxis,
    domain=0:1,
]
    \pgfmathsetmacro{\fmax}{0.2}
    \addplot[ultra thick, smooth, color=purple, domain=0:\fmax] {x};
    \addplot[ultra thick, smooth, color=purple, domain=\fmax:1-\fmax, forget plot] {\fmax};
    \addplot[ultra thick, smooth, color=purple, domain=1-\fmax:1, forget plot] {1 - x};
\end{axis}
\end{tikzpicture}
&
\begin{tikzpicture}
\begin{axis}[
    fluxaxis,
    domain=0:1,
    ymin=0, ymax=0.28,
]
    \pgfmathsetmacro{\rhoc}{0.3}
    \pgfmathsetmacro{\A}{0.25*exp(1)/\rhoc}
    \addplot[ultra thick, smooth, color=red] {\A*x*exp(-x/\rhoc)};
\end{axis}
\end{tikzpicture}

\\[-2pt]


\centering\footnotesize Greenshields
&
\centering\footnotesize Triangular
&
\centering\footnotesize Skewed triangular
&
\centering\footnotesize Trapezoidal
&
\centering\footnotesize Underwood

\end{tabularx}
\endgroup

\caption{Traffic fluxes used in the experiments. From left to right: Greenshields, triangular, skewed triangular, trapezoidal, and Underwood.}
\label{fig:traffic-fluxes}
\end{figure}

\paragraph{Data.}
Reference solutions are generated by the exact Lax--Hopf formula for
equal-width piecewise-constant initial data.  The training set uses
Riemann-equal data with two segments; the test set uses piecewise-equal data
with ten segments.  Thus the benchmark tests generalization from single-jump
Riemann problems to multi-discontinuity piecewise problems. For each trajectory,
segment densities are sampled as
\[
  k_m \sim \mathrm{Uniform}(0.03u_{\max},0.97u_{\max}).
\]
 The first reference time slice is set to the sampled initial condition, so every method starts from the same exact $u(0,\cdot)$. 

\paragraph{Grid and CFL.}

We discretize the spatial domain $[0,1]$ using $N_x=128$ uniform cells and the time interval $[0,T]$, with $T=0.35$, using a nominal resolution of $N_t=100$ time steps.
When necessary, we increase $N_t$ to ensure that the CFL condition 
\[
  \max_{u\in[0.03u_{\max},\,0.97u_{\max}]}
  |f'(u)|\frac{\Delta t}{\Delta x}
  \le 0.25
\]
is satisfied on the density range sampled by the data generator.  This avoids
comparing solvers under unstable time steps for fluxes with fast characteristic
speeds.


\paragraph{Neural finite-volume models.}
All learned methods use a finite-volume rollout with conservative interface-flux updates. In the implementation, the state is projected back to the physical interval after each update for stability, as described in equation~\eqref{eq:nfvm-clipped-update}.
All neural finite-volume models use a one-dimensional convolutional flux network. 
At each time step, the model receives a local spatio-temporal stencil of cell averages around each cell interface and outputs the corresponding numerical interface flux. 
We use the notation $\mathrm{NFV}^b_a$ for a neural flux that takes $b$ past time levels as input channels and uses a spatial stencil of width $a$ cells. 
The first convolution predicts interface fluxes from cells adjacent to the interface, so its kernel width is $a-1$.
We evaluate three stencils:
\[
\begin{array}{c|c|c}
\toprule
\text{variant} & \text{time channels} & \text{interface stencil width}\\
\midrule
\mathrm{NFV}^{1}_{3} & 1 & 2\\
\mathrm{NFV}^{1}_{5} & 1 & 4\\
\mathrm{NFV}^{5}_{5} & 5 & 4\\
\bottomrule
\end{array}
\]
The default neural flux is a one-dimensional convolutional network with hidden
width $64$, depth $4$, and SiLU activations. 

\paragraph{Training protocol.}
For each flow, we generate 512 training trajectories, 64 validation
trajectories, and 128 test trajectories. 
Each neural model is trained for 1000 epochs with Adam, learning rate $10^{-3}$, batch size 32, and gradient-norm clipping at 1.  Gradient clipping is used only for numerical stability of autoregressive rollouts and is fixed across neural methods.

\paragraph{Training objectives.}
We compare three neural training objectives.  Supervised NFV minimizes a
discounted rollout MSE against the exact reference solution.  For predicted
rollout $u$ and reference $u^\star$, the full-horizon form is
\[
  \mathcal L_{\rm sup}
  =
  \frac{1}{N_tN_x}
  \sum_{n,j}
  \gamma^{N_t-1-n}
  \left(u_j^n-(u^\star)_j^n\right)^2,
  \qquad \gamma=0.99.
\]
Weak UNFV minimizes a spatial weak-form residual using compactly supported
spatial polynomial test functions.  For a spatial test $p$, define
\begin{equation}
  R^n(v,g;p)
  =
  \Delta x\sum_i
  \frac{v_i^{n+1}-v_i^n}{\Delta t}p_i
  -
  \Delta x\sum_i g_i^n p_i'
  +
  g_{N_x-1}^n p_{N_x-1}
  -
  g_0^n p_0 .
  \label{eq:experimental-spatial-residual}
\end{equation}
This form comes from testing the conservation law only in space. 

For weak training, $v_i^n=u_i^n$ and $g_i^n=f(u_i^n)$, and the loss
averages $(R^n)^2$ over samples, times, and tests.  EUNFV uses the same
spatial residual but applies it to Kru\v{z}kov entropy pairs
\[
  \eta_c(u)=|u-c|,
  \qquad
  q_c(u)=\operatorname{sgn}(u-c)(f(u)-f(c)).
\]
With the sign choice in \eqref{eq:experimental-spatial-residual}, entropy
admissibility corresponds to $R^n(\eta_c(u),q_c(u);p)\le 0$ for
nonnegative $p$.  The entropy loss therefore penalizes the squared positive
part,
\[
  \left(R^n(\eta_c(u),q_c(u);p)_+\right)^2.
\]
We also include the two entropy pairs $(u,f(u))$ and
$(-u,-f(u))$, which cover every $c \in \mathbb{R} \setminus [0,u_{\max}]$ as explained in~\ref{subsec:entropyloss} and make the one-sided entropy objective control the
weak conservation residual under the same test sampling.  Unless otherwise
stated, weak and entropy training use compact spatial polynomials of degree 50,
resampled every 50 epochs.

\paragraph{Classical baselines.}
In our experiments, the classical baselines are Godunov and WENO5.  Godunov uses the scalar
Riemann interface flux.  WENO5 uses global Lax--Friedrichs flux splitting, fifth-order WENO reconstruction, and SSP-RK3 time stepping.  Both classical solvers and neural rollouts are timed on GPU.

\subsection{Metrics}

For a predicted rollout $\widehat u$ and reference $u^\star$, both
represented as tensors in $\mathbb R^{N_t\times N_x}$, we report
spacetime accuracy metrics.  The main accuracy metric is spacetime RMSE,
reported as $L_2$:
\[
  L_2
  =
  \left(
  \frac{1}{N_t N_x}
  \sum_{n=0}^{N_t-1}
  \sum_{j=0}^{N_x-1}
  \left|
  \widehat u_{j}^n-(u^\star)_{j}^n
  \right|^2
  \right)^{1/2}.
\]
\aeedit{We focus on spacetime metrics rather than only final-time metrics because the
learned schemes are autoregressive solvers whose entire rollouts should remain
accurate.} Final-time metrics can depend strongly on the selected horizon and
may hide transient errors or cancellations along the trajectory.  By contrast,
spacetime metrics evaluate the full evolution and therefore penalize errors in
wave speed, shock location, and transient dynamics that may not be visible from
final-time metrics alone.  

To measure admissibility, we report the mean one-sided entropy violation,
\[
  \mathrm{EntViolation}
  =
  \operatorname{mean}_{s,n,p,c}
  \left(R^n(\eta_c(\widehat u_s),q_c(\widehat u_s);p)\right)_+,
\]
where $p$ ranges over nonnegative spatial tests and $c$ over Kru\v{z}kov entropy levels.  To measure high-frequency oscillations, we
report positive total-variation excess.  For a fixed sample and time level
$n$, write $\widehat u^n=(\widehat u_{j}^n)_j$ and define the discrete
total variation
\[
  \mathrm{TV}_h(\widehat u^n)
  =
  \sum_{j=0}^{N_x-2}
  \left|
  \widehat u_{j+1}^n-\widehat u_{j}^n
  \right|.
\]
The reported TV-excess metric is
\[
  \mathrm{TVExcess}
  =
  \frac{1}{N_t}
  \sum_{n}
  \left(
  \mathrm{TV}_h(\widehat u^n)
  -
  \mathrm{TV}_h((u^\star)^n)
  \right)_+ .
\]
This metric intentionally measures only positive excess variation.  Positive
excess indicates spurious oscillatory variation relative to the reference
solution, whereas negative variation corresponds to a different failure mode,
namely excessive diffusion or oversmoothing.

\subsection{Main results}

Table~\ref{tab:exp-best-flow} reports the best classical and best neural method
for each flow by spacetime RMSE.  A neural/classical ratio below one means that
the best neural model improves on the best classical baseline.  The learned
solvers are competitive with strong classical methods.
This indicates that neural finite-volume fluxes trained on Riemann data can generalize well to multi-discontinuity piecewise data, and are competitive with other classical schemes.

\begin{table}[t]
\centering
\caption{Best spacetime RMSE by flow in the reported benchmark.  A neural/classical ratio below one indicates that the best neural method outperforms the best classical baseline.}
\label{tab:exp-best-flow}
\begin{tabular}{llllr}
\toprule
Flow & best classical & RMSE & best neural & neural/classical \\
\midrule
Greenshields & WENO5 & $1.273{\times}10^{-1}$ & $\mathrm{NFV}^{1}_{3}$-EUNFV & 1.040 \\
Skewed triangular & WENO5 & $4.728{\times}10^{-2}$ & $\mathrm{NFV}^{5}_{5}$-supervised & 0.994 \\
Trapezoidal & Godunov & $3.271{\times}10^{-2}$ & $\mathrm{NFV}^{1}_{5}$-supervised & 1.212 \\
Triangular & WENO5 & $3.999{\times}10^{-2}$ & $\mathrm{NFV}^{5}_{5}$-supervised & 1.048 \\
Underwood & WENO5 & $3.830{\times}10^{-2}$ & $\mathrm{NFV}^{1}_{5}$-weak & 0.977 \\
\bottomrule
\end{tabular}
\end{table}

The entropy loss primarily improves entropy admissibility.  Across the tested stencils $\mathrm{NFV}^{1}_{3}$, $\mathrm{NFV}^{1}_{5}$, and $\mathrm{NFV}^{5}_{5}$, EUNFV achieves the lowest entropy violation  among the neural methods on every flow. It also improves on WENO5 for every flux except the trapezoidal one. The monotone Godunov scheme, however, still has a lower but comparable mean entropy violation ($1.97\times10^{-3}$ vs.\ $2.56\times10^{-3}$, Fig.~2); EUNFV improves on it only for the Greenshields and Underwood fluxes.


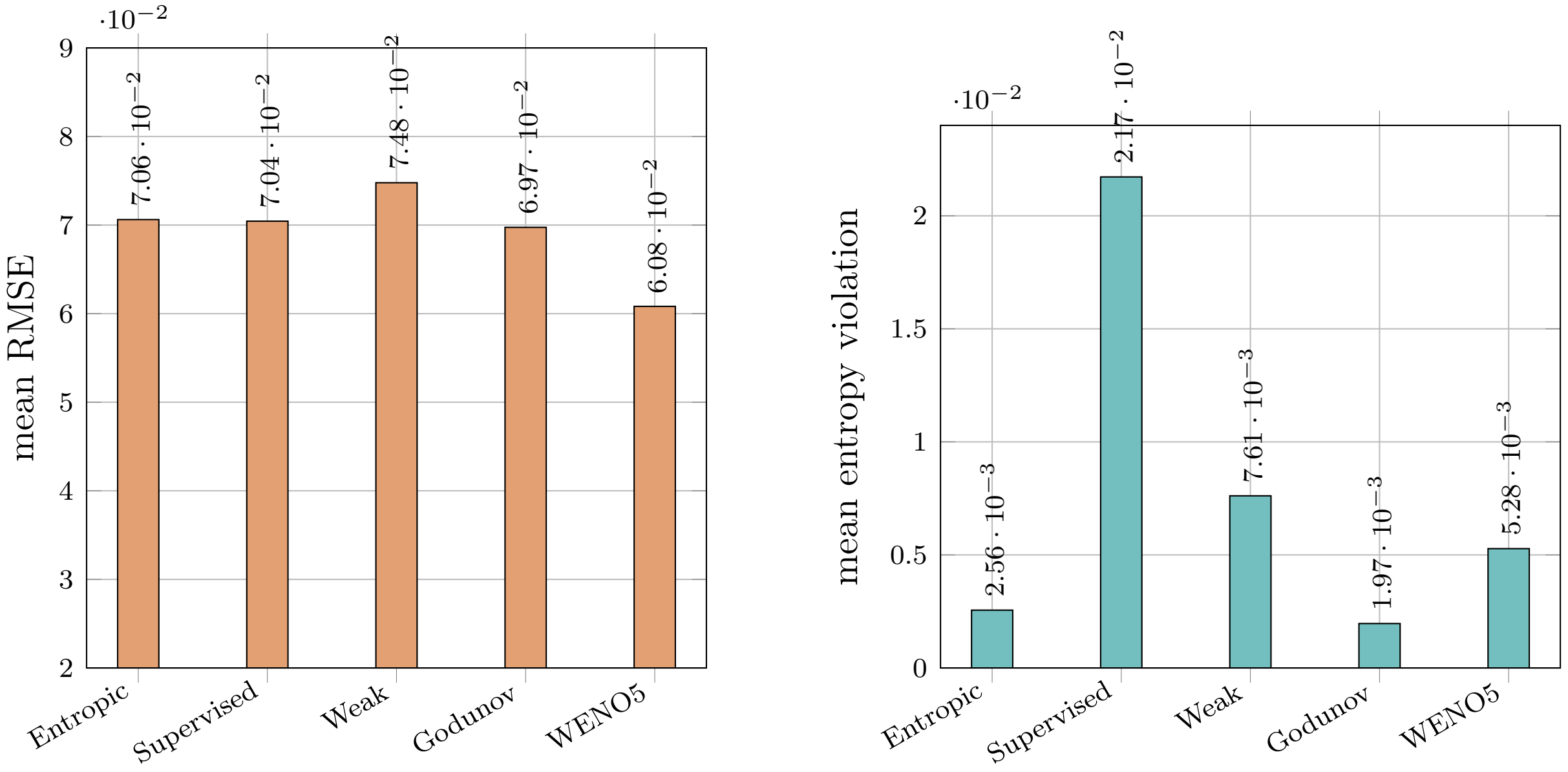
\begin{figure}[t]
\centering

\begin{minipage}[t]{0.48\textwidth}
\centering
\begin{tikzpicture}
\begin{axis}[
  ybar,
  width=\linewidth,
  height=\linewidth,
  ymin=0.02,ymax=0.09,
  ylabel={mean RMSE},
  symbolic x coords={Entropic,Supervised,Weak,Godunov,WENO5},
  xtick=data,
  x tick label style={rotate=30,anchor=east,font=\scriptsize},
  nodes near coords,
  every node near coord/.append style={font=\scriptsize,rotate=90,anchor=west},
  bar width=12pt,
  grid=major,
  tick label style={font=\scriptsize},
]
\addplot[fill=burntorange!55] coordinates {(Entropic,0.07062) (Supervised,0.07044) (Weak,0.07478) (Godunov,0.06974) (WENO5,0.06082)};
\end{axis}
\end{tikzpicture}
\end{minipage}
\hfill
\begin{minipage}[t]{0.48\textwidth}
\centering
\begin{tikzpicture}
\begin{axis}[
  ybar,
  width=\linewidth,
  height=0.9\linewidth,
  ymin=0,ymax=0.024,
  ylabel={mean entropy violation},
  symbolic x coords={Entropic,Supervised,Weak,Godunov,WENO5},
  xtick=data,
  x tick label style={rotate=30,anchor=east,font=\scriptsize},
  nodes near coords,
  every node near coord/.append style={font=\scriptsize,rotate=90,anchor=west},
  bar width=12pt,
  grid=major,
  tick label style={font=\scriptsize},
]
\addplot[fill=darkcyan!55] coordinates {(Entropic,0.002557) (Supervised,0.02172) (Weak,0.007614) (Godunov,0.001965) (WENO5,0.005278)};
\end{axis}
\end{tikzpicture}
\end{minipage}

\vspace{1mm}
\caption{Accuracy--admissibility tradeoff.  EUNFV preserves competitive spacetime RMSE while reducing entropy violation relative to supervised NFV and weak UNFV.}
\label{fig:objective-l2-entropy}
\end{figure}

Figure~\ref{fig:objective-l2-entropy} summarizes mean neural behavior across flows
and runs.  Entropy and supervised training are close in average RMSE,
while plain weak training is slightly worse.  The main difference is
admissibility: entropy-weak training reduces mean entropy violation by a factor of 8 relative to supervised training. 

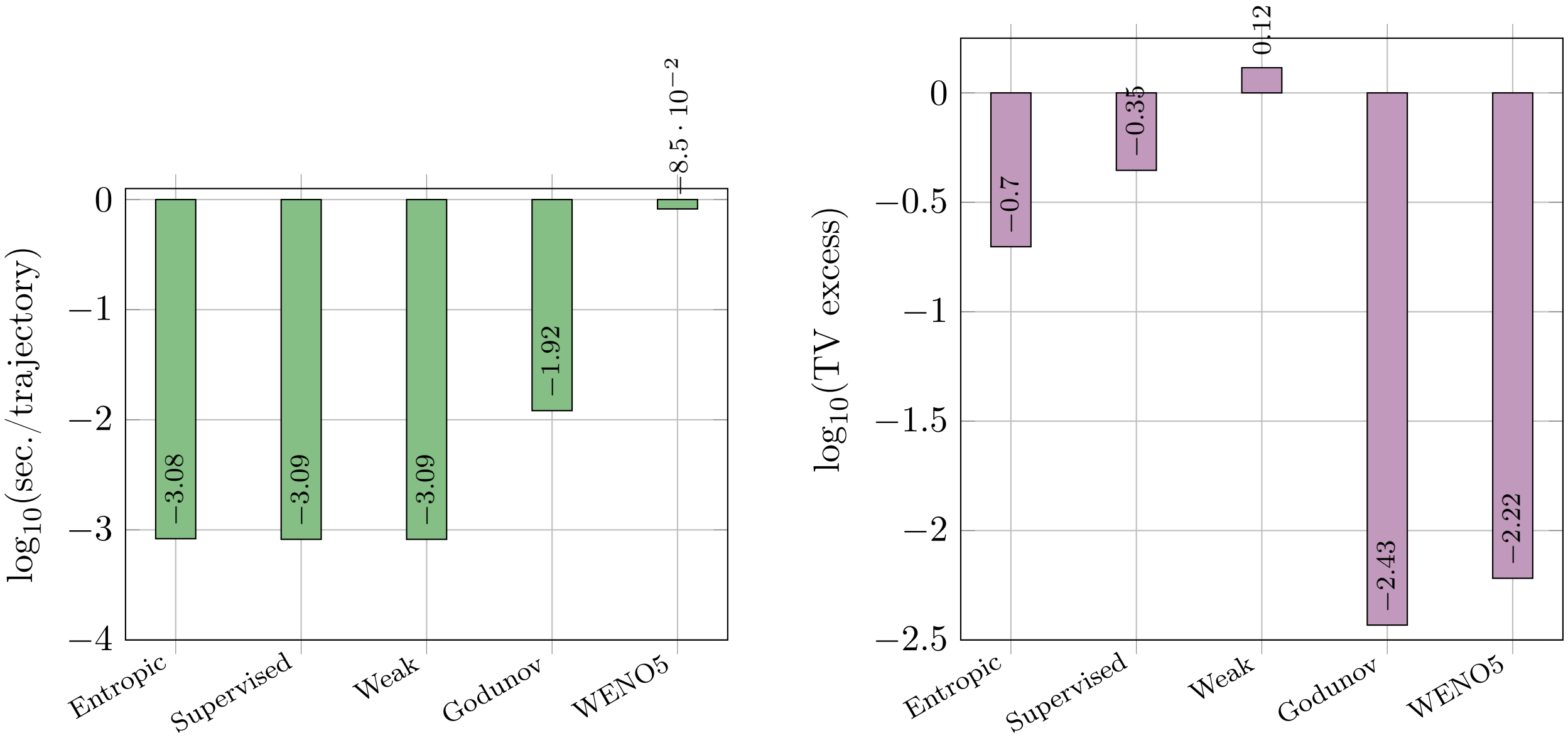
\begin{figure}[t]
\centering

\begin{minipage}[t]{0.48\textwidth}
\centering
\begin{tikzpicture}
\begin{axis}[
  ybar,
  width=\linewidth,
  height=0.8\linewidth,
  ymin=-4.0,ymax=0.1,
  ylabel={$\log_{10}$(sec./trajectory)},
  symbolic x coords={Entropic,Supervised,Weak,Godunov,WENO5},
  xtick=data,
  x tick label style={rotate=30,anchor=east,font=\scriptsize},
  nodes near coords,
  every node near coord/.append style={font=\scriptsize,rotate=90,anchor=west},
  bar width=12pt,
  grid=major,
]
\addplot[fill=forestgreen!55] coordinates {
  (Entropic,-3.080)
  (Supervised,-3.086)
  (Weak,-3.086)
  (Godunov,-1.917)
  (WENO5,-0.085)
};
\end{axis}
\end{tikzpicture}
\end{minipage}
\hfill
\begin{minipage}[t]{0.48\textwidth}
\centering
\begin{tikzpicture}
\begin{axis}[
  ybar,
  width=\linewidth,
  height=\linewidth,
  ymin=-2.5,ymax=0.25,
  ylabel={$\log_{10}$(TV excess)},
  symbolic x coords={Entropic,Supervised,Weak,Godunov,WENO5},
  xtick=data,
  x tick label style={rotate=30,anchor=east,font=\scriptsize},
  nodes near coords,
  every node near coord/.append style={font=\scriptsize,rotate=90,anchor=west},
  bar width=12pt,
  grid=major,
]
\addplot[fill=plum!55] coordinates {
  (Entropic,-0.703)
  (Supervised,-0.354)
  (Weak,0.115)
  (Godunov,-2.432)
  (WENO5,-2.218)
};
\end{axis}
\end{tikzpicture}
\end{minipage}

\vspace{1mm}
\caption{Runtime and total-variation comparison across methods. Neural inference is substantially faster than the classical baselines, while EUNFV reduces TV excess relative to weak UNFV. Classical solvers are less oscillatory as expected.}
\label{fig:runtime-tv}
\end{figure}

Figure~\ref{fig:runtime-tv} further shows that entropy training reduces spurious oscillatory variation in neural rollouts.  
Weak UNFV can achieve a small weak residual while still producing solutions with large total-variation excess, indicating that weak consistency alone does not prevent non-entropic high-frequency artifacts.  By contrast, EUNFV lowers TV excess relative to weak UNFV in all 15 flux--stencil combinations and relative to supervised NFV in 13 of them; the exceptions are the trapezoidal flux with NFV$^1_5$ and NFV$^5_5$ (Tables 15--16).
This behaviour emerges without having the EUNFV impose a monotone or bounded TV constraint. 



\subsection{Runtime}

A major practical advantage of neural finite-volume solvers is their amortized inference speed.   Generic neural rollouts take approximately $4.4\times10^{-4}$ to $1.6\times10^{-3}$ seconds per trajectory.  Godunov takes approximately $8.6\times10^{-3}$ to $1.8\times10^{-2}$ seconds per trajectory, and WENO5 takes approximately $6.0\times10^{-1}$ to $1.28$ seconds per trajectory.  
Thus, after training, neural rollouts are roughly one order of magnitude faster than Godunov and nearly three orders of magnitude faster than WENO5.

This does not take into account the end-to-end total cost:  training the neural models is expensive, and EUNFV is the most costly neural objective because it evaluates many entropy levels and nonnegative test functions.  Once trained, however, the neural finite-volume update is parallelizable and can be performed very fast.

\subsection{Grid-transfer experiment}

\begin{figure}[t]
\centering
\includegraphics[width=0.72\linewidth]{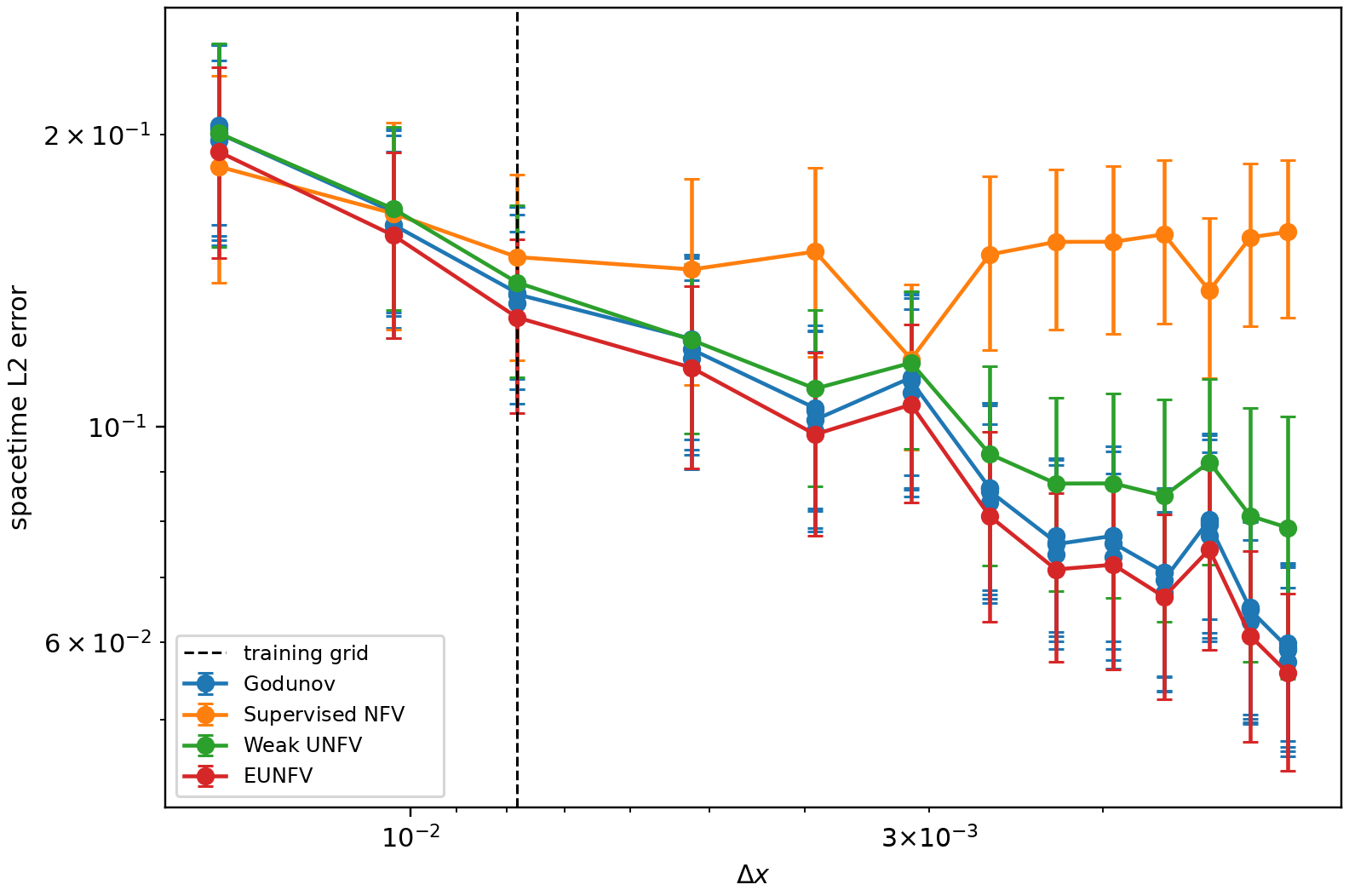}
\caption{Grid transfer of NFV$^1_3$ checkpoints on the Greenshields flux. Models are trained once on the grid marked by the dashed line ($N_x=128$) and evaluated without retraining on thirteen grids with $\Delta t/\Delta x = 0.1$.}
\label{fig:exp-convergence}
\end{figure}

We additionally test whether trained neural fluxes transfer across spacetime
grids.  In Figure~\ref{fig:exp-convergence}, flux checkpoints trained at one
resolution are evaluated without retraining on thirteen grids from $N_x=64$ to
$N_x=768$, with a fixed $\Delta t/\Delta x=0.1$.
This evaluates the generalizability of the learned flux as a practical numerical scheme.
The results show that learned fluxes can transfer across grid resolution, although they do not uniformly inherit the best convergence behavior of classical solvers.


\section{Discussion and limitations}
\label{sec:discussion}

The experiments suggest that the weak-entropy objective has an admissibility bias for unsupervised neural finite-volume training. In particular, weak-form training alone can reduce the distributional residual while still producing rollouts with entropy violations or excess oscillatory variation. By contrast, the proposed entropy-weak loss penalizes the one-sided Kružkov residuals and therefore discourages violations that are invisible to a symmetric weak residual. This is reflected empirically in lower entropy violation and lower positive TV excess, while maintaining spacetime RMSE comparable to supervised neural finite-volume models and classical baselines.

A limitation concerns invariant-domain preservation. In the experiments, neural rollouts are projected to the physical density interval after each update.
The projection is nonexpansive in \(\ell^\infty\), so the stability-based approximation and finite-sample arguments extend to the projected rollout. 

A natural direction for future work is to design neural flux parametrizations that preserve invariant domains through conservative mechanisms, such as learned flux limiters or monotone flux architectures, rather than through pointwise clipping.

Finally, the runtime results should be interpreted as amortized inference comparisons. Training the neural models is more expensive than running a classical solver once, and the entropy-weak objective is the most costly neural objective because it evaluates multiple entropy levels and nonnegative test functions. Once trained, however, the learned finite-volume update is highly parallelizable and can be evaluated rapidly. This makes the method most relevant in settings where many rollouts are required after training, or where a learned flux can be reused across many initial conditions.

\aekedit{

The experiments should also be interpreted in light of the relative
simplicity of the chosen problem. One-dimensional scalar traffic conservation laws are a setting in which classical finite-volume solvers such as Godunov and WENO are already highly effective and robust. The goal of EUNFV is therefore not to replace these methods on simple scalar problems, but to show the promise of such methods and provide a fast amortized neural surrogate that preserves the finite-volume structure while improving entropy admissibility relative to weak-form neural training. Once trained, the learned flux can be reused across many initial conditions and evaluated rapidly, which makes the approach most relevant when many rollouts are required.

A natural direction for future work is to test entropy-admissible neural
finite-volume solvers on more complex conservation laws and larger-scale
settings, where classical solvers may become more prohibitively expensive or where repeated queries make neural inference more attractive. This includes systems of conservation laws, multi-dimensional problems, heterogeneous fluxes, networks of PDEs, and inverse or control settings in which the solver must be evaluated many times.

}

\section{Conclusion}
\label{sec:conclusion}
We introduced an unsupervised neural finite-volume method trained with a Kružkov entropy penalty
for scalar conservation laws. The main motivation is that weak-form loss alone does not necessarily select the physically admissible solution. A learned finite-volume solver trained only to minimize a symmetric weak residual may therefore approximate a non-entropic weak solution. To address this issue, we proposed a weak-entropy loss based on one-sided Kružkov entropy inequalities.

The unsupervised method trains with entropy residuals evaluated against nonnegative test functions and a finite set of entropy pairs. Including the two linear entropy pairs links the entropy objective back to the weak residual, so that driving the weak-entropy loss to zero also controls weak-form consistency under the same sampling.

On the theoretical side, we recalled that weak-form training can admit exact non-entropic minimizers, and showed that a weak-entropy residual vanishing on refined banks of tests and entropy levels forces the rollouts of arbitrary learned fluxes to converge to the entropy solution. We further showed that ReLU fluxes whose depth grows logarithmically in the target accuracy and the inverse mesh size achieve a weak-entropy loss arbitrarily close to that of the Lax--Friedrichs scheme, hence arbitrarily small under mesh refinement, and that empirical minimizers are near-optimal for finitely supported distributions of initial data. 

Numerically, the entropy-weak objective improves admissibility compared with supervised and weak-form neural finite-volume baselines. Across the famous LWR traffic fluxes and three stencils, EUNFV attains the lowest entropy violation among the neural methods in every case, and reduces positive TV excess relative to weak UNFV in every case and relative to supervised NFV in all but two (trapezoidal flux, wider stencils), while remaining competitive in spacetime RMSE. These results support the central claim that entropy information is important for unsupervised learning of hyperbolic conservation laws.

\section*{Declarations}
\aekedit{\paragraph{Funding.} Liao-Cho Innovation Chair funded this research.}
\paragraph{Competing interests.} The authors have no competing interests to declare that are relevant to the content of this article.
\paragraph{Data and code availability.} All data were generated synthetically by the procedures described in Section~\ref{sec:experiments}. The source code used to implement the proposed method is available from the corresponding author upon request.

\paragraph{Use of AI tools.} The authors used an AI assistant in the implementation, and during writing to find the example of proposition~\ref{prop:weak-blind} and draft the proof of theorem~\ref{thm:entropy-selection}.
All results were verified by the authors, who take full responsibility for the content.

\bibliographystyle{spmpsci}      
\bibliography{references,references2}

\appendix

\section{Proofs of the theorems and lemmas}

\subsection{Proof of Theorem~\ref{thm:wEnt-approx}}
\label{proof:wEnt-approx}
\begin{proof}

Fix $\epsilon>0$, $R>0$, and $N\in\mathbb N^*$.
By the ReLU approximation theorem of Yarotsky~\cite[Theorem 1]{yarotsky2017errorboundsapproximationsdeep}, 
there exists a neural flux
\(F_{\theta_{\mathrm{LxF}}}\) with
\[
\|F_{\theta_{\mathrm{LxF}}}-F_{\mathrm{LxF}}\|_\infty
\le
\epsilon_0
\]
and depth
\[
\mathcal O\!\left(\log(\epsilon_0^{-1})\right).
\]
We choose $\epsilon_0$ below.  

\noindent
Let $\Theta_{\epsilon,N}$ be a neural-flux class of the
corresponding depth that contains $\theta_{\mathrm{LxF}}$. 
Then
\[
\inf_{\theta\in\Theta_{\epsilon,N}}
\mathcal L_{\mathrm{wEnt}}(F_\theta)
\le
\mathcal L_{\mathrm{wEnt}}(F_{\theta_{\mathrm{LxF}}}).
\]
We need to bound
\[
\left|
\mathcal L_{\mathrm{wEnt}}(F_{\theta_{\mathrm{LxF}}})
-
\mathcal L_{\mathrm{wEnt}}(F_{\mathrm{LxF}})
\right|.
\]

\noindent
Using the definition:
\begin{align*}
&\mathcal{L}_{\mathrm{wEnt}}(F_{\theta_{\text{LxF}}}) - \mathcal{L}_{\mathrm{wEnt}}(F_{\text{LxF}}) \\
&= \mathbb{E}_{u_0, \varphi, \eta}\left[(-\mathcal{E}_{\eta}[H_N(F_{\theta_{\text{LxF}}})(u_0);\varphi])_+^2 - (-\mathcal{E}_{\eta}[H_N(F_{\text{LxF}})(u_0);\varphi])_+^2\right].
\end{align*}
For fixed $u_0, \varphi, \eta_c$, define
\[
l_{\eta_c}(F, u_0, \varphi) := \left(-\int_0^T\!\!\int_{\mathbb{R}} \big(\eta_c(H_N(F)(u_0))\,\partial_t\varphi + q_c(H_N(F)(u_0))\,\partial_x\varphi\big) - \int_{\mathbb{R}} \eta_c(u_0)\,\varphi(\cdot, 0)\right)_+^2.
\]
Using $(a^2 - b^2) = (a-b)(a+b)$:
\begin{align*}
&l_{\eta_c}(F_{\theta_{\text{LxF}}}, u_0, \varphi) - l_{\eta_c}(F_{\text{LxF}}, u_0, \varphi) \\
&= \left[\sqrt{l_{\eta_c}(F_{\theta_{\text{LxF}}}, u_0, \varphi)} - \sqrt{l_{\eta_c}(F_{\text{LxF}}, u_0, \varphi)}\right]
 \times \left[\sqrt{l_{\eta_c}(F_{\theta_{\text{LxF}}}, u_0, \varphi)} + \sqrt{l_{\eta_c}(F_{\text{LxF}}, u_0, \varphi)}\right].
\end{align*}

\noindent
Let $H_N^F = H_N(F)(u_0)$ and $H_N^G = H_N(G)(u_0)$ for brevity. \\
Using: $ \left| a_+ - b_+\right| \leq \left| a - b\right| $, we have:
\begin{align*}
\sqrt{l_{\eta_c}(F, u_0, \varphi)} - \sqrt{l_{\eta_c}(G, u_0, \varphi)}
& \leq\left|\int_0^T\!\!\int_{\mathbb{R}} \big(\eta_c(H_N^F)\,\partial_t\varphi + q_c(H_N^F)\,\partial_x\varphi\big) - \big(\eta_c(H_N^G)\,\partial_t\varphi + q_c(H_N^G)\,\partial_x\varphi\big)\right| \\
&\leq \int_0^T\!\!\int_{\mathbb{R}} |\eta_c(H_N^F) - \eta_c(H_N^G)|\,|\partial_t\varphi| + |q_c(H_N^F) - q_c(H_N^G)|\,|\partial_x\varphi|.
\end{align*}
Since $\eta_c$ and $q_c$ are Lipschitz (because $u$ and $f$ are Lipschitz), let $L_\eta, L_q$ be their Lipschitz constants and $L_{\max}:=\max\{L_\eta,L_q,1\}$. Since $\operatorname{supp}\varphi\subset D\times[0,T)$ and $\|\partial_t\varphi\|_\infty,\|\partial_x\varphi\|_\infty\le\|\varphi\|_\Phi\le R$ \footnote{By definition of the norm $\|.\|_\Phi$ in~\ref{eq:test-norm}},
\begin{align*}
\sqrt{l_{\eta_c}(F, u_0, \varphi)} - \sqrt{l_{\eta_c}(G, u_0, \varphi)}
&\leq L_\eta \|\partial_t\varphi\|_\infty \int_0^T\!\!\int_{D} |H_N^F - H_N^G| + L_q \|\partial_x\varphi\|_\infty \int_0^T\!\!\int_{D} |H_N^F - H_N^G| \\
&\leq 2L_{\max} R\, \|H_N^F - H_N^G\|_{L^1(D\times(0,T))}.
\end{align*}

\noindent
By Lemma~\ref{lem:L1-stability}, $\|H_N(F_{\theta_{\text{LxF}}})(u_0) - H_N(F_{\text{LxF}})(u_0)\|_{L^1(D\times(0,T))} \leq A_N \|F_{\theta_{\text{LxF}}} - F_{\text{LxF}}\|_\infty$, where
\[
A_N := \frac{\ell_{N,A}\,(T+\Delta t_N)^2}{\Delta x_N}.
\]
Therefore,
\[
\boxed{
\left|\sqrt{l_{\eta_c}(F_{\theta_{\text{LxF}}}, u_0, \varphi)} - \sqrt{l_{\eta_c}(F_{\text{LxF}}, u_0, \varphi)}\right| \leq 2L_{\max} A_N R \|F_{\theta_{\text{LxF}}} - F_{\text{LxF}}\|_\infty.
}
\]

\noindent
Similarly, we can rewrite and bound the sum term as follows. Using $|a_+ + b_+| \leq \max(|a + b|,|a - b|)$,  we get:
\begin{align*}
&|\sqrt{l_{\eta_c}(F,u_0,\varphi)} + \sqrt{l_{\eta_c}(G,u_0,\varphi)}| \\
&\leq \max(|(-\mathcal{E}_{\eta}[H_N(F)(u_0);\varphi]) - (-\mathcal{E}_{\eta}[H_N(G)(u_0);\varphi])|, \quad |(-\mathcal{E}_{\eta}[H_N(F)(u_0);\varphi]) + (-\mathcal{E}_{\eta}[H_N(G)(u_0);\varphi])|).
\end{align*}
For the first term, bounding $|H_N^F-H_N^G|$ by its supremum and using $\|\partial_t\varphi\|_{L^1}+\|\partial_x\varphi\|_{L^1}\le R$,
\[
|(-\mathcal{E}_{\eta}[H_N(F)(u_0);\varphi]) - (-\mathcal{E}_{\eta}[H_N(G)(u_0);\varphi])| \leq L_{\max} R\,\|H_N^F - H_N^G\|_\infty .
\]

\noindent
For the second term, using the triangle inequality, for fixed $u_0, \varphi$:
\begin{align*}
&|(-\mathcal{E}_{\eta}[H_N(F)(u_0);\varphi]) + (-\mathcal{E}_{\eta}[H_N(G)(u_0);\varphi])|\\
&\le \int_0^T\!\!\int_{\mathbb{R}}
\Big(
|\eta_c(H_N^F) + \eta_c(H_N^G)|\,|\partial_t \varphi|
+ |q_c(H_N^F) + q_c(H_N^G)|\,|\partial_x \varphi|
\Big)\,dx\,dt
+ 2\!\int_{\mathbb{R}} |\eta_c(u_0)|\,|\varphi(\cdot, 0)|\,dx.
\end{align*}
Using the decomposition $a+b = (a-b) + 2b$, the Lipschitz bounds
\[
|\eta_c(a) - \eta_c(b)| \le L_\eta |a-b|, \quad
|q_c(a) - q_c(b)| \le L_q |a-b|,
\]
and $|\eta_c(v)|\le L_{\max}C$, $|q_c(v)|\le L_{\max}C$ for $v\in I$, where $C \overset{\mathrm{def}}{=} \max \left\{ u_{\max},\, \max_{u \in [0, u_{\max}]} |f(u)| \right\}$, we obtain
\begin{align*}
|\eta_c(H_N^F) + \eta_c(H_N^G)|\,|\partial_t\varphi|
&\le (L_{\max}\|H_N^F - H_N^G\|_\infty + 2L_{\max} C)\,|\partial_t\varphi|, \\
|q_c(H_N^F) + q_c(H_N^G)|\,|\partial_x\varphi|
&\le (L_{\max}\|H_N^F - H_N^G\|_\infty + 2L_{\max} C)\,|\partial_x\varphi|.
\end{align*}
Integrating over $(0,T)\times\mathbb R$ and using $\|\partial_t\varphi\|_{L^1}+\|\partial_x\varphi\|_{L^1}\le R$ and $\|\varphi(\cdot,0)\|_{L^1}\le R$ yields
\[
|(-\mathcal{E}_{\eta}[H_N(F)(u_0);\varphi]) + (-\mathcal{E}_{\eta}[H_N(G)(u_0);\varphi])|
\le (L_{\max}\|H_N^F - H_N^G\|_\infty + 2L_{\max}C) R + 2u_{\max}R.
\]
\aekcomment{Remark/comment for the revision: This is different from the Hoeffding problem that was in the other paper. I realized we're in a bounded case since we do projections so we don't need the dependence on $A_N$ in this place (thus the 5), but the structure is the same, the asymptotic complexity didn't change, and I can go back and use the other version. }

Both rollouts take values in $I$ (by the projection for the neural flux and by the maximum principle for Lax--Friedrichs), so $\|H_N^F - H_N^G\|_\infty \le u_{\max}\le C$. Hence, using $L_{\max}\ge1$,
\[
\boxed{
|\sqrt{l_{\eta_c}(F,u_0,\varphi)} + \sqrt{l_{\eta_c}(G,u_0,\varphi)}|
\le \max\{3L_{\max}CR + 2u_{\max}R,\ L_{\max}CR\}
\le 5\,L_{\max} C R.
}
\]
Thus:
\[
\boxed{
|l_{\eta_c}(F_{\theta_{\text{LxF}}}, u_0, \varphi) - l_{\eta_c}(F_{\text{LxF}}, u_0, \varphi)| \leq 10\,C L_{\max}^2 R^2 A_N \|F_{\theta_{\text{LxF}}} - F_{\text{LxF}}\|_\infty.
}
\]
Taking expectation over $u_0$, $\varphi$ and $\eta$, then the infimum over $\theta$, and using $\|F_{\theta_{\mathrm{LxF}}}-F_{\mathrm{LxF}}\|_\infty \leq \epsilon_0$:
\[
\inf_{\theta\in\Theta_{\epsilon,N}}
\mathcal L_{\mathrm{wEnt}}(F_\theta)
\le
\mathcal{L}_{\mathrm{wEnt}}(F_{\theta_{\text{LxF}}})
\le
\mathcal L_{\mathrm{wEnt}}(F_{\mathrm{LxF}})
+
10\,C L_{\max}^2R^2A_N\,\epsilon_0 .
\]
It is therefore enough to take
\[
\epsilon_0
:=
\frac{\epsilon}{10\,C L_{\max}^2R^2A_N},
\]
which gives
\[
\inf_{\theta\in\Theta_{\epsilon,N}}
\mathcal L_{\mathrm{wEnt}}(F_\theta)
\le
\mathcal L_{\mathrm{wEnt}}(F_{\mathrm{LxF}})
+
\epsilon,
\qquad
\log\left(\frac1{\epsilon_0}\right)
=
\log\left(\frac1\epsilon\right)
+2\log R
+\log\bigl(10\,CL_{\max}^2\bigr)
+\log A_N .
\]
Finally
\footnote{Recall that $\ell_{N,A}$ was defined in Lemma~\ref{lem:L1-stability}}
, $\log A_N=\log\ell_{N,A}+2\log(T+\Delta t_N)+\log(1/\Delta x_N)$, and $\ell_{N,A}\le 2A+4T/\alpha+5\Delta x_N$ is bounded uniformly in $N$ (for $\Delta t_N\le T$). Hence the required depth is
\[
\mathcal O\!\left(
\log\!\left(\frac1\epsilon\right)
+
\log\!\left(\frac1{\Delta x_N}\right)
+
\log(1+R)
\right),
\]
with constants depending on $f$, $\alpha$, $T$ and $A$.
\qed
\end{proof}

\subsection{Proof of lemma~\ref{lem:LxF-wEnt-converge-detailed}}\label{proof:LxF-wEnt-converge-detailed}
\begin{proof}
Fix $\eta\in\mathcal K$, $u_0\in\mathcal U_0$ and $\varphi\in\Phi_R^+$ which was defined in subsection~\ref{subsec:Weak-residual}. Set
\[
v_N := H_N(u_0),\qquad v^*:=H^*(u_0).
\]
By the definition of the weak-entropy functional (the initial term depends only on $u_0$) we have
\begin{align*}
\mathcal E_\eta[v_N;\varphi] - \mathcal E_\eta[v^*;\varphi]
&= \int_0^T\!\!\int_{\mathbb{R}} \big(\eta(v_N)-\eta(v^*)\big)\partial_t\varphi
+ \big(q(v_N)-q(v^*)\big)\partial_x\varphi \,dx\,dt.
\end{align*}
Using the Lipschitz bounds and $\|\partial_t\varphi\|_\infty,\|\partial_x\varphi\|_\infty\le R$ we obtain
\begin{equation}
\label{eq:eta-diff-bound}
\big|\mathcal E_\eta[v_N;\varphi] - \mathcal E_\eta[v^*;\varphi]\big|
\le (L_\eta+L_q)\,R \,\|v_N-v^*\|_{L^1(D\times(0,T))}.
\end{equation}

By hypothesis (1), the Lax-Friedrichs approximations
converge strongly in $L^1(D\times(0,T))$ to the entropy
solution $v^*$ for every admissible initial data $u_0$.
Since $\eta$ and $q$ are Lipschitz continuous on $I$,
and the derivatives of $\varphi$ are bounded by $R$,
the preceding estimate yields
\[
\bigl|
\mathcal E_\eta[v_N;\varphi]
-\mathcal E_\eta[v^*;\varphi]
\bigr|
\le
(L_\eta+L_q)R
\|v_N-v^*\|_{L^1(D\times(0,T))}
\xrightarrow[N\to\infty]{}0.
\]
Thus, the weak-entropy functional is continuous with
respect to the strong $L^1$ convergence of the numerical
solutions.

Moreover, since $v^*$ is the entropy solution, it
satisfies
$\mathcal E_\eta[v^*;\varphi]\ge0$
for every nonnegative admissible test function, and $(-\mathcal E_\eta[v^*;\varphi])_+ = 0.$
Using the fact that the positive-part function is
$1$-Lipschitz, we obtain
\[
\begin{aligned}
(-\mathcal E_\eta[v_N;\varphi])_+^2
&\le
\bigl|
\mathcal E_\eta[v_N;\varphi]
-\mathcal E_\eta[v^*;\varphi]
\bigr|^2\\
&\le
(L_\eta+L_q)^2R^2
\|v_N-v^*\|_{L^1(D\times(0,T))}^2.
\end{aligned}
\]





Consequently, for each fixed $(u_0,\varphi)$,
\[
(-\mathcal E_\eta[v_N;\varphi])_+ \xrightarrow[N\to\infty]{} 0.
\]

To take the expectations we apply dominated convergence. For every $N$,
\begin{align*}
\big|(-\mathcal E_\eta[v_N;\varphi])_+\big|
&\le |\mathcal E_\eta[v_N;\varphi]| \\
&\le \int_0^T\!\!\int_{\mathbb{R}} \big(|\eta(v_N)|\,|\partial_t\varphi| + |q(v_N)|\,|\partial_x\varphi|\big)\,dx\,dt
+ \int_{\mathbb{R}} |\eta(u_0)|\,|\varphi(\cdot, 0)|\,dx.
\end{align*}
Using the uniform bounds $|\eta(v_N)|\le\|\eta\|_\infty$, $|q(v_N)|\le\|q\|_\infty$ and $\|\varphi\|_\Phi\le R$ this yields the uniform bound
\[
\big|(-\mathcal E_\eta[v_N;\varphi])_+\big| \le B_\eta
\qquad\text{with}\qquad
B_\eta := \big(\max(\|\eta\|_\infty,\|q\|_\infty)\big)R\, + \|\eta\|_\infty\,R\,.
\]
Hence $(-\mathcal E_\eta[v_N;\varphi])_+^2\le B_\eta^2$ for all $N,u_0,\varphi$, and $B_\eta^2$ is integrable under the product probability measure on $(u_0,\varphi)$. By dominated convergence,
\[
\mathbb E_{u_0,\varphi}\big[(-\mathcal E_\eta[v_N;\varphi])_+^2\big]\xrightarrow[N\to\infty]{}0.
\]

Since $\mathcal K$ is finite, averaging over $\eta\in\mathcal K$ (or taking the supremum over a finite set, or using the dominated convergence since $\|\eta\|_\infty$ can be bounded uniformly with respect to $\eta$) preserves the limit; therefore
\[
\mathcal L_{\mathrm{wEnt}}(F_{\mathrm{LxF}})=\mathbb E_{\eta\in\mathcal K}\,\mathbb E_{u_0,\varphi}\big[(-\mathcal E_\eta[v_N;\varphi])_+^2\big]\xrightarrow[N\to\infty]{}0.
\]

This completes the proof.

\qed
\end{proof}

\subsection{Proof of Lemma~\ref{lem:L1-stability}}
\label{proof:L1-stability}
\begin{proof}
We denote $F:=F_{\mathrm{LxF}}$, $\alpha=\Delta t_N/\Delta x_N$, let $w^n$ and $v^n$ be the rollouts of $G$ (projected) and $F$, and $\delta^n:=w^n-v^n$; then $\delta^0=0$.

\emph{Structure of the Lax--Friedrichs update.} We have $h_N(u,F)_j=\tfrac12(u_{j-1}+u_{j+1})-\tfrac\alpha2\bigl(f(u_{j+1})-f(u_{j-1})\bigr)$. Hence for $a,b\in I^{\mathbb Z}$,
\begin{equation}
\label{eq:plusminus}
h_N(a,F)_j-h_N(b,F)_j=\tfrac12(1+\alpha s_{j-1})(a_{j-1}-b_{j-1})+\tfrac12(1-\alpha s_{j+1})(a_{j+1}-b_{j+1}),
\end{equation}
where $s_k$ denotes the divided difference
\[
s_k=s_k(a,b):=
\begin{cases}
\displaystyle
\frac{f(a_k)-f(b_k)}{a_k-b_k},
& a_k\neq b_k,\\[6pt]
0, & a_k=b_k.
\end{cases}
\]
Since $f$ is Lipschitz continuous and the CFL
condition holds,
\[
|s_k|
\le \|f'\|_{L^\infty(I)}
\le\frac1\alpha.
\]
 Since $|s_k|\le\sup_I|f'|\le 1/\alpha$ by the CFL condition, both coefficients lie in $[0,1]$, and for each $k$ the two coefficients multiplying $a_k-b_k$ (in the updates of cells $k+1$ and $k-1$) sum to $1$ (See remark~\ref{remark:sum1}). In particular the Lax-Friedrichs update satisfies the maximum principle, so $v^n\in I^{\mathbb Z}$ and the projection is inactive on $v$.

\emph{One step.} Since $w^n\in I^{\mathbb Z}$ and $P_I$ is $1$-Lipschitz pointwise, and using equation~\ref{eq:plusminus} with $a,b$ replaced by $u_{j-1}, u_{j+1}$, we get  
\begin{align*}
|\delta^{n+1}_j|&\le|h_N(w^n,G)_j-h_N(w^n,F)_j|+|h_N(w^n,F)_j-h_N(v^n,F)_j|\\
&\le2\alpha\epsilon_0+\tfrac12(1+\alpha s_{j-1})|\delta^n_{j-1}|+\tfrac12(1-\alpha s_{j+1})|\delta^n_{j+1}| .
\end{align*}

\emph{Shrinking domains of dependence.} Let $J:=\lceil A/\Delta x_N\rceil+1$, so that the cells $|j|\le J$ cover $D=[-A,A]$, and $J_n:=J+N_T-n$. Summing the one-step bound over $|j|\le J_{n+1}$, each $|\delta^n_k|$ with $|k|\le J_{n+1}+1=J_n$ receives total weight at most $1$, so
\[
e^{n+1}:=\Delta x_N\sum_{|j|\le J_{n+1}}|\delta^{n+1}_j|\le e^n+2\alpha\epsilon_0\,\Delta x_N(2J_0+1)\le e^n+2\alpha\ell_{N,A}\epsilon_0,
\]
since $\Delta x_N(2J+2N_T+1)\le 2A+5\Delta x_N+2N_T\Delta x_N$ and $N_T\Delta x_N=N_T\Delta t_N/\alpha\le(T+\Delta t_N)/\alpha$. Hence $e^n\le2\alpha n\ell_{N,A}\epsilon_0$, and since $J\le J_n$,
\[
\|H_N(G)(u_0)-H_N(F)(u_0)\|_{L^1(D\times(0,T))}\le\sum_{n=0}^{N_T-1}\Delta t_N\,e^n\le\alpha\ell_{N,A}\epsilon_0\,\Delta t_NN_T^2\le\frac{\ell_{N,A}(T+\Delta t_N)^2}{\Delta x_N}\epsilon_0,
\]
using $N_T<(T+\Delta t_N)/\Delta t_N$ and $\alpha/\Delta t_N=1/\Delta x_N$.
\qed
\end{proof}

\begin{remark}
\label{remark:sum1}
The Lax--Friedrichs update can be written as
\[
h_N(u,F_{\mathrm{LxF}})_j
=
\frac{1+\alpha s_j}{2}u_{j-1}
+
\frac{1-\alpha s_j}{2}u_{j+1},
\]
where $s_j$ is 
\[
s_j:=
\begin{cases}
\displaystyle
\frac{f(u_{j-1})-f(u_{j+1})}{u_{j-1}-u_{j+1}},
& u_{j-1}\neq u_{j+1},\\[6pt]
0, & u_{j-1}=u_{j+1}.
\end{cases}
\]
The CFL condition implies $|\alpha s_j|\le 1$.
Hence the coefficients are nonnegative and
sum to one, so the update preserves $I$.
Consequently, projection is inactive for the
Lax--Friedrichs rollout.
\end{remark}

\subsection{Proof of Proposition~\ref{prop:weak-blind}}
\label{proof:weak-blind}
\begin{proof}
Consistency is direct, and $F_{\mathrm{Roe}}$ is Lipschitz on $I^2$ as a product and sum of bounded Lipschitz functions.

\emph{(i)} The cell averages of $u_0$ are $0.8$ left of the interface $x=0$ and $0.2$ right of it. Interfaces between equal states carry the flux $f(0.8)=f(0.2)=0.16$, and the interface at $x=0$ carries $F_{\mathrm{Roe}}(0.8,0.2)=0.16-\tfrac12|1-1|\,(-0.6)=0.16$. All interface fluxes are equal, so every update is the identity, the projection is inactive, and $H_N(F_{\mathrm{Roe}})(u_0)\equiv u_0$. For $\varphi\in C^1_c(\mathbb R\times[0,T))$, since $u_0$ does not depend on $t$ and $\int_0^T\partial_t\varphi\,dt=-\varphi(\cdot,0)$,
\[
\int_0^T\!\!\int_{\mathbb R} u_0\,\partial_t\varphi+\int_{\mathbb R} u_0\,\varphi(\cdot,0)=0,
\qquad
\int_0^T\!\!\int_{\mathbb R} f(u_0)\,\partial_x\varphi=\int_0^T\bigl(f(0.8)-f(0.2)\bigr)\varphi(0,t)\,dt=0,
\]
so $\mathcal R[u_0;\varphi]=0$.

\emph{(ii)}
Let $w=u_0$, which is stationary and has a single discontinuity at $x=0$, with left and right states $w_L=0.8$ and $w_R=0.2$. By definition of the weak-entropy functional, \[
\begin{aligned}
\mathcal E_{\eta_c}[w;\varphi]
={}&
\int_0^T\!\!\int_{\mathbb R}
\bigl(
\eta_c(w)\partial_t\varphi
+q_c(w)\partial_x\varphi
\bigr)\,dx\,dt\\
&+\int_{\mathbb R}
\eta_c(u_0)\varphi(\cdot,0)\,dx.
\end{aligned}
\]
Since $w=u_0$ is independent of time and $\varphi(\cdot,T)=0$, integration in time gives \[
\int_0^T\!\!\int_{\mathbb R}
\eta_c(w)\partial_t\varphi\,dx\,dt
=
-\int_{\mathbb R}
\eta_c(u_0)\varphi(\cdot,0)\,dx.
\]
Thus the temporal and initial terms cancel.

Moreover, $q_c(w)$ is constant on each side of $x=0$. Splitting the spatial integral at the discontinuity, we obtain
\[
\begin{aligned}
&\int_0^T\!\!\int_{\mathbb R}
q_c(w)\partial_x\varphi\,dx\,dt\\
&=
\int_0^T
\left[
q_c(w_L)\int_{-\infty}^0\partial_x\varphi\,dx
+
q_c(w_R)\int_0^\infty\partial_x\varphi\,dx
\right]dt\\
&=
\bigl(q_c(w_L)-q_c(w_R)\bigr)
\int_0^T\varphi(0,t)\,dt.
\end{aligned}
\]
Here we used the compact support of $\varphi$, which implies
\[
\int_{-\infty}^0\partial_x\varphi\,dx
=\varphi(0,t),
\qquad
\int_0^\infty\partial_x\varphi\,dx
=-\varphi(0,t).
\]
Consequently,
\[
\boxed{
\mathcal E_{\eta_c}[w;\varphi]
=
-[q_c]\int_0^T\varphi(0,t)\,dt,
}
\]
where $[q_c]:=q_c(w_R)-q_c(w_L)$ denotes the jump of the entropy flux.

For $c\in(0.2,0.8)$, the Kru\v{z}kov entropy flux $q_c(u)=\operatorname{sgn}(u-c)(f(u)-f(c))$ satisfies
\[
q_c(0.2)=f(c)-0.16,
\qquad
q_c(0.8)=0.16-f(c).
\]
Therefore,
\[
[q_c]=2f(c)-0.32=2c(1-c)-0.32>0.
\]
For every nonnegative test function $\varphi$,
\[
\mathcal E_{\eta_c}[w;\varphi]
=
-\bigl(2c(1-c)-0.32\bigr)
\int_0^T\varphi(0,t)\,dt
\le0,
\]
with strict inequality whenever $\varphi(0,\cdot)\not\equiv0$.

For $c\le0.2$ or $c\ge0.8$, both states lie on the same side of $c$, so \[
[q_c]=\pm(f(0.2)-f(0.8))=0.
\]
Finally, for the linear entropies $\eta_\pm$, the entropy residual equals $\pm\mathcal R[w;\varphi]=0$.


\emph{(iii)} The characteristic speeds $f'(0.8)=-0.6<0<0.6=f'(0.2)$ diverge, so the entropy solution is the rarefaction fan of Appendix~\ref{appdx:entropy}, which differs from $u_0$ for every $t>0$; hence $\|H_N(F_{\mathrm{Roe}})(u_0)-H^*(u_0)\|_{L^1}$ is a positive constant independent of $N$.
\qed
\end{proof}

\subsection{Proof of Theorem~\ref{thm:entropy-selection}}
\label{proof:entropy-selection}

\begin{proof}
Let $Q_T:=\mathbb R\times(0,T)$ and
$I=[0,u_{\max}]$. Set
\[
\mathrm{Lip}_f:=\operatorname{Lip}_I(f),
\qquad
B_I:=\max\{u_{\max},2\|f\|_{L^\infty(I)}\}.
\]
For every $c\in I$, the Kružkov entropy pair
\[
\eta_c(u)=|u-c|,
\qquad
q_c(u)=\operatorname{sgn}(u-c)(f(u)-f(c))
\]
satisfies
\[
|\eta_c(u)|\le u_{\max},
\qquad
|q_c(u)|\le 2\|f\|_{L^\infty(I)}
\]
for all $u\in I$.
We extend $f$ to a Lipschitz function on $\mathbb R$, for instance by taking it constant outside $I$. This extension is needed only to define entropy fluxes for levels $c\notin I$; as shown in Step~4, the resulting constants cancel from the weak-entropy inequalities.

\medskip
\noindent
\emph{Step 1 (Getting a Young-measure limit).}
By hypothesis, the sequence $(v_N)$ takes values in the compact interval $I$. Consequently,
\[
\sup_N\|v_N\|_{L^\infty(Q_T)}
\le u_{\max}.
\]

The uniform $L^\infty$ bound does not imply strong compactness, since oscillations may persist. Strong $L^1$ convergence would allow us to pass to the limit under the integrals defining the weak-entropy functional. However, such convergence is not guaranteed by our assumptions. We therefore use the fundamental theorem of Young measures to find a nonlinear weak-$\star$ limit~\cite[Proposition~1]{ChainaisHillairet1999}.

Since $(v_N)$ is uniformly bounded in $L^\infty(Q_T)$ and takes values in the compact set $I$, there exist a subsequence\footnote{We use the same labeling for the subsequence} and a measurable family of probability measures
\[
(x,t)\longmapsto\nu_{x,t}\in\mathcal P(I)
\]
such that, for every $g\in C(I)$ and
$\psi\in L^1(Q_T)$,
\[
\begin{aligned}
\lim_{N\to\infty}
\int_{Q_T}g(v_N(x,t))\psi(x,t)\,dx\,dt
=
\int_{Q_T}
\left(
\int_I g(\lambda)\,d\nu_{x,t}(\lambda)
\right)\psi(x,t)\,dx\,dt.
\end{aligned}
\]
Intuitively $\nu_{x,t}$ describes the possible oscillations of the sequence at the space-time point $(x,t)$.

\noindent
Following the nonlinear weak-$\star$ formulation of~\cite[Definition~3 and Proposition~1]{ChainaisHillairet1999}, the Young measure admits a process representation
\[
\mathbf v:Q_T\times(0,1)\to I
\]
such that
\[
\int_I g(\lambda)\,d\nu_{x,t}(\lambda)
=
\int_0^1g(\mathbf v(x,t,a))\,da
\]
for every $g\in C(I)$ and almost every $(x,t)$.

Thus, along the extracted subsequence,
\[
\boxed{
\begin{aligned}
&\lim_{N\to\infty}
\int_{Q_T}g(v_N)\psi\,dx\,dt\\
&\quad=
\int_{Q_T}\int_0^1
g(\mathbf v(x,t,a))\psi(x,t)
\,da\,dx\,dt.
\end{aligned}
}
\]

This nonlinear weak-$\star$ convergence allows us to pass to the limit in the entropy functions and their fluxes, without assuming strong convergence of the original sequence.



\emph{Step 2 (inequalities on the banks).} For an entropy pair $(\eta,q)$ in $\{(\eta_c,q_c):c\in I\}\cup\{(\eta_\pm,q_\pm)\}$ and $\varphi\in\Phi^+$, define the process residual
\[
\mathcal E_\eta[\mathbf v;\varphi]:=\int_0^1\!\!\int_{Q_T}\bigl(\eta(\mathbf v)\,\partial_t\varphi+q(\mathbf v)\,\partial_x\varphi\bigr)\,dx\,dt\,da+\int_{\mathbb R}\eta(u_0)\,\varphi(\cdot,0)\,dx .
\]
Since $\eta,q\in C(I)$ and $\partial_t\varphi,\partial_x\varphi\in L^1(Q_T)$, Step~1 gives $\mathcal E_\eta[v_N;\varphi]\to\mathcal E_\eta[\mathbf v;\varphi]$. Fix $M$, $\varphi\in\Phi_M$ (introduced in Definition~\ref{def:banks}) and $\eta\in\mathcal K_M$. By (B\ref{item:B1}), $(\varphi,\eta)\in\Phi_N\times\mathcal K_N$ for all $N\ge M$, so $(-\mathcal E_\eta[v_N;\varphi])_+\le\rho_N(v_N;u_0)\to0$, and by continuity of $s\mapsto s_+$,
\[
\mathcal E_\eta[\mathbf v;\varphi]\ge0\qquad\text{for all }\varphi\in\textstyle\bigcup_N\Phi_N,\ \eta\in\bigcup_N\mathcal K_N .
\]

\emph{Step 3 (all tests, all levels in $I$).} The map $\varphi\mapsto\mathcal E_\eta[\mathbf v;\varphi]$ is linear and satisfies $|\mathcal E_\eta[\mathbf v;\varphi]|\le B_I\|\varphi\|_{\Phi,1}$ ($\|.\|_{\Phi,1}$ was defined in Equation~\ref{eq:phi1}). Nonnegativity is preserved under nonnegative combinations and under limits in $\|\cdot\|_{\Phi,1}$, so by (B2), $\mathcal E_\eta[\mathbf v;\varphi]\ge0$ for all $\varphi\in\Phi^+$ and all $\eta\in\bigcup_N\mathcal K_N$. Since $q_c(u)=f(\max\{u,c\})-f(\min\{u,c\})$, one has $|\eta_{c'}-\eta_c|\le|c'-c|$ and $|q_{c'}-q_c|\le\mathrm{Lip}_f|c'-c|$ on $I$; hence $|\mathcal E_{\eta_{c'}}[\mathbf v;\varphi]-\mathcal E_{\eta_c}[\mathbf v;\varphi]|\le\max\{1,\mathrm{Lip}_f\}\,|c'-c|\,\|\varphi\|_{\Phi,1}$. By (B3), every $c\in I$ is a limit of levels in $\bigcup_NC_N$, so the inequality holds for every $c\in I$.

\emph{Step 4 (weak formulation and levels outside $I$).} Both $\eta_+$ and $\eta_-=-\eta_+$ belong to every $\mathcal K_N$, so $\mathcal E_{\eta_+}[\mathbf v;\varphi]=-\mathcal E_{\eta_-}[\mathbf v;\varphi]$ is both $\ge0$ and $\le0$, i.e.\ $\mathcal E_{\eta_+}[\mathbf v;\varphi]=0$ for $\varphi\in\Phi^+$. By linearity this extends to all $\varphi\in C^1_c(\mathbb R\times[0,T))$: write $\varphi=(\varphi+\kappa\chi)-\kappa\chi$ with $\chi\in\Phi^+$, $\chi\ge1$ on $\operatorname{supp}\varphi$, and $\kappa=\|\varphi\|_\infty$. For $c<0$ one has $\eta_c(u)=u-c$ and $q_c(u)=f(u)-f(c)$ for $u\in I$; since $\int_0^T\!\int_{\mathbb R}\partial_t\varphi=-\int_{\mathbb R}\varphi(\cdot,0)$ and $\int_0^T\!\int_{\mathbb R}\partial_x\varphi=0$, the constants cancel and $\mathcal E_{\eta_c}[\mathbf v;\varphi]=\mathcal E_{\eta_+}[\mathbf v;\varphi]=0$. Similarly $\mathcal E_{\eta_c}[\mathbf v;\varphi]=\mathcal E_{\eta_-}[\mathbf v;\varphi]=0$ for $c>u_{\max}$. Thus, for every $\kappa\in\mathbb R$ and every $\varphi\in\Phi^+$,
\[
\int_0^1\!\!\int_{Q_T}\Bigl(|\mathbf v-\kappa|\,\partial_t\varphi+\bigl(f(\mathbf v\vee\kappa)-f(\mathbf v\wedge\kappa)\bigr)\partial_x\varphi\Bigr)\,dx\,dt\,da+\int_{\mathbb R}|u_0-\kappa|\,\varphi(\cdot,0)\,dx\ \ge\ 0,
\]
i.e.\ $\mathbf v$ is an entropy process solution in the sense of~\cite{EymardGallouetHerbin1995}, see also~\cite[Def.~2]{ChainaisHillairet1999}.

\emph{Step 5 (Uniqueness and strong convergence).}
By Step~4, $\mathbf v$ is an entropy process solution associated with the initial datum $u_0$. Let $u^*:=H^*(u_0)$ be the unique Kružkov entropy solution. Then
\[
\mathbf u^*(x,t,a):=u^*(x,t)
\]
is also an entropy process solution.

We use the uniqueness argument for entropy process solutions based on Kružkov's doubling-of-variables technique \cite[Lemma~5]{ChainaisHillairet1999}; see also~\cite{EymardGallouetHerbin1995}.
In the present setting of an autonomous Lipschitz flux, this argument uses the estimate
\[
|f(r)-f(s)|
\le \mathrm{Lip}_f|r-s|,
\qquad r,s\in I.
\]
Thus the corresponding local $L^1$ comparison argument applies to the present Lipschitz flux.





Since $\mathbf v$ and $\mathbf u^*$ have the same
initial datum, for every $R>0$ and almost every
$t\in(0,T)$,
\[
\begin{aligned}
&\int_{-R}^{R}\int_0^1
|\mathbf v(x,t,a)-u^*(x,t)|\,da\,dx\\
&\quad\le
\int_{-R-\mathrm{Lip}_f t}^{R+\mathrm{Lip}_f t}
|u_0(x)-u_0(x)|\,dx
=0.
\end{aligned}
\]
The integrand is nonnegative, so
\[
\mathbf v(x,t,a)=u^*(x,t)
\quad\text{for a.e. }(x,t,a).
\]
In other words, the limiting Young measure is a Dirac mass,
\[
\nu_{x,t}=\delta_{u^*(x,t)}
\quad\text{for a.e. }(x,t)\in Q_T.
\]

We now show that this identification implies
strong convergence of the extracted subsequence.

By Step~1, for every $g\in C(I)$ and
$\psi\in L^1(Q_T)$,
\[
\int_{Q_T}g(v_N)\psi\,dx\,dt
\longrightarrow
\int_{Q_T}g(u^*)\psi\,dx\,dt.
\]

Fix a compact set
$K\subset\mathbb R\times[0,T)$.
Taking $g(s)=s^2$ and $\psi=\mathbf 1_K$,
we obtain
\[
\int_Kv_N^2\,dx\,dt
\longrightarrow
\int_K(u^*)^2\,dx\,dt.
\]
Similarly, taking $g(s)=s$ and
$\psi=\mathbf 1_Ku^*$, which belongs to
$L^1(Q_T)$ since $u^*$ is bounded and
$K$ has finite measure, gives
\[
\int_Kv_Nu^*\,dx\,dt
\longrightarrow
\int_K(u^*)^2\,dx\,dt.
\]

Expanding the squared difference,
\[
\begin{aligned}
\int_K|v_N-u^*|^2\,dx\,dt
&=
\int_Kv_N^2\,dx\,dt\\
&\quad-2\int_Kv_Nu^*\,dx\,dt\\
&\quad+\int_K(u^*)^2\,dx\,dt,
\end{aligned}
\]
we conclude that
\[
\int_K|v_N-u^*|^2\,dx\,dt
\xrightarrow[N\to\infty]{}0.
\]
Thus $v_N\to u^*$ strongly in
$L^2_{\mathrm{loc}}(Q_T)$.

For $1\le p<2$, H\"older's inequality gives
\[
\|v_N-u^*\|_{L^p(K)}
\le
|K|^{1/p-1/2}
\|v_N-u^*\|_{L^2(K)}
\longrightarrow0.
\]
For $p>2$, since both $v_N$ and $u^*$
take values in $I=[0,u_{\max}]$,
\[
\begin{aligned}
\int_K|v_N-u^*|^p\,dx\,dt
&\le
u_{\max}^{p-2}
\int_K|v_N-u^*|^2\,dx\,dt\\
&\longrightarrow0.
\end{aligned}
\]
Consequently, along the extracted subsequence,
\[
v_N\longrightarrow u^*
\quad\text{in }L^p_{\mathrm{loc}}(Q_T)
\quad\text{for every }1\le p<\infty.
\]

Finally, we remove the subsequence extraction.
Suppose that the full sequence did not converge
to $u^*$ in $L^p(K)$ for some compact $K$
and some finite $p$.
Then there would exist $\varepsilon>0$
and a subsequence $(v_{N_j})$ such that
\[
\|v_{N_j}-u^*\|_{L^p(K)}
\ge\varepsilon
\qquad\text{for every }j.
\]
However, this subsequence still satisfies
the uniform $L^\infty$ bound and
$\rho_{N_j}(v_{N_j};u_0)\to0$.
Applying the preceding argument, it admits
a further subsequence converging strongly
to $u^*$ in $L^p(K)$, a contradiction.

Therefore, the entire sequence satisfies
\[
\boxed{
v_N\longrightarrow H^*(u_0)
\quad\text{in }L^p_{\mathrm{loc}}
(\mathbb R\times[0,T))
\quad\text{for every }1\le p<\infty.
}
\]
This completes the proof. 
\qed
\end{proof}

\subsection{Proof of Theorem~\ref{thm:wEnt-sample-complexity}}
\label{proof:wEnt-sample-complexity}

For fixed
$R>0$ and $N\in\mathbb N$, define the loss class
\[
\mathcal M_{R,N}
:=
\left\{
u_0 \mapsto m_{R,N}^{\mathrm{wEnt}}(F_\theta,u_0)
\;:\;
\theta\in\Theta
\right\},
\]
where
\[
m_{R,N}^{\mathrm{wEnt}}(F_\theta,u_0)
:=
\mathbb E_{\varphi\sim\Phi_R^+}\mathbb E_{\eta\sim\mathcal K}
\bigl(-\mathcal E_\eta[H_N(F_\theta)(u_0);\varphi]\bigr)_+^2 .
\]
For $\alpha>0$, let
\[
\mathcal N_\infty(\alpha,\mathcal M_{R,N})
\]
denote the covering number of $\mathcal M_{R,N}$ with respect to the supremum norm on
$\operatorname{supp}\mathcal U_0$.

\begin{proof}
We write $m_\theta(u_0):=m_{R,N}^{\mathrm{wEnt}}(F_\theta,u_0)$.

\paragraph{Step 1: boundedness.}
For any $\eta\in\mathcal K$ and $\varphi\in\Phi_R^+$,
\[
\bigl(-\mathcal E_\eta[H_N(F_\theta)(u_0);\varphi]\bigr)_+^2
\le
\bigl|\mathcal E_\eta[H_N(F_\theta)(u_0);\varphi]\bigr|^2 .
\]
Since the numerical solution takes values in the bounded interval $I$, the entropy pairs
$(\eta,q)$ are uniformly bounded on $I$, and $\|\varphi\|_\Phi\le R$, there exists a constant
$B<\infty$ such that
\[
0\le m_\theta(u_0)\le B^2
\qquad
\text{for all }\theta\in\Theta,\;u_0\in\operatorname{supp}\mathcal U_0 .
\]

\paragraph{Step 2: uniform convergence.}
Fix $\alpha>0$ and let
\[
M_\alpha:=\mathcal N_\infty(\alpha,\mathcal M_{R,N}).
\]
Choose an $\alpha$-cover
\[
\{g_1,\dots,g_{M_\alpha}\}
\]
of $\mathcal M_{R,N}$ in the supremum norm on $\operatorname{supp}\mathcal U_0$.
For each fixed $g_j$, Hoeffding's inequality gives
\[
\mathbb P\left(
\left|
\frac1{n_s}\sum_{i=1}^{n_s}g_j(u_0^i)
-
\mathbb E[g_j(u_0)]
\right|
>t
\right)
\le
2\exp\left(-\frac{2n_s t^2}{B^4}\right).
\]
Taking a union bound over the finite cover gives
\[
\mathbb P\left(
\max_{1\le j\le M_\alpha}
\left|
\frac1{n_s}\sum_{i=1}^{n_s}g_j(u_0^i)
-
\mathbb E[g_j(u_0)]
\right|
>t
\right)
\le
2M_\alpha\exp\left(-\frac{2n_s t^2}{B^4}\right).
\]
Thus, with probability at least $1-\delta$,
\[
\max_{1\le j\le M_\alpha}
\left|
\frac1{n_s}\sum_{i=1}^{n_s}g_j(u_0^i)
-
\mathbb E[g_j(u_0)]
\right|
\le
B^2
\sqrt{
\frac{\log(2M_\alpha/\delta)}{2n_s}
}.
\]
Now take any $\theta\in\Theta$. By the definition of the cover, there exists $g_j$ such that
\[
\sup_{u_0\in\operatorname{supp}\mathcal U_0}
|m_\theta(u_0)-g_j(u_0)|
\le \alpha .
\]
Therefore,
\[
\left|
\mathcal L_{\mathrm{wEnt}}(F_\theta)
-
\widehat{\mathcal L}_{\mathrm{wEnt}}^{\,n_s}(F_\theta)
\right|
\le
2\alpha
+
B^2
\sqrt{
\frac{\log(2M_\alpha/\delta)}{2n_s}
}.
\]
Taking the supremum over $\theta\in\Theta$ yields
\[
\sup_{\theta\in\Theta}
\left|
\mathcal L_{\mathrm{wEnt}}(F_\theta)
-
\widehat{\mathcal L}_{\mathrm{wEnt}}^{\,n_s}(F_\theta)
\right|
\le
2\alpha
+
B^2
\sqrt{
\frac{\log(2\mathcal N_\infty(\alpha,\mathcal M_{R,N})/\delta)}{2n_s}
}.
\]
Call the right-hand side $\Delta_{n_s,\alpha,\delta}$.

\paragraph{Step 3: empirical minimization.}
We have
\[
\widehat{\mathcal L}_{\mathrm{wEnt}}^{\,n_s}
(F_{\widehat\theta_{\mathrm{wEnt}}^{\,n_s}})
:=
\inf_{\theta\in\Theta}
\widehat{\mathcal L}_{\mathrm{wEnt}}^{\,n_s}(F_\theta).
\]
Using the uniform deviation bound twice,
\begin{align*}
\mathcal L_{\mathrm{wEnt}}
(F_{\widehat\theta_{\mathrm{wEnt}}^{\,n_s}})
&\le
\widehat{\mathcal L}_{\mathrm{wEnt}}^{\,n_s}
(F_{\widehat\theta_{\mathrm{wEnt}}^{\,n_s}})
+
\Delta_{n_s,\alpha,\delta} \\
&=     
\inf_{\theta\in\Theta}
\widehat{\mathcal L}_{\mathrm{wEnt}}^{\,n_s}(F_\theta)
+
\Delta_{n_s,\alpha,\delta} \\
&\le
\inf_{\theta\in\Theta}
\mathcal L_{\mathrm{wEnt}}(F_\theta)
+
2\Delta_{n_s,\alpha,\delta}.
\end{align*}
Substituting the value of $\Delta_{n_s,\alpha,\delta}$ gives
\[
\mathcal L_{\mathrm{wEnt}}
(F_{\widehat\theta_{\mathrm{wEnt}}^{\,n_s}})
\le
\inf_{\theta\in\Theta}
\mathcal L_{\mathrm{wEnt}}(F_\theta)
+
4\alpha
+
2B^2
\sqrt{
\frac{\log(2\mathcal N_\infty(\alpha,\mathcal M_{R,N})/\delta)}{2n_s}
} .
\]
This gives the desired result by choosing 
$\alpha=\varepsilon/8$, and
\[
n_s
\ge
\frac{8B^4}{\varepsilon^2}
\log\!\left(
\frac{2\mathcal N_\infty(\varepsilon/8,\mathcal M_{R,N})}{\delta}
\right).
\]
\qed
\end{proof}

\section{Why is the entropy solution more valuable than a weak one?}
\label{appdx:entropy}
Weak solutions enforce conservation, but they are not necessarily
unique. Conservation alone only says that the correct amount of mass
crosses a discontinuity. It does not determine whether the
discontinuity has the correct physical direction of information flow.
\emph{Entropy conditions} are added to select the physically
meaningful weak solution.

\subsection{Rankine--Hugoniot Condition}

Suppose a discontinuity separates a left state $u_L$ from a right
state $u_R$, and suppose the discontinuity moves with speed $s$.
The \textbf{Rankine--Hugoniot condition} is
\begin{equation}
  s\,[u] = [f(u)],
\end{equation}
where
\begin{equation}
  [u] = u_R - u_L, \qquad [f(u)] = f(u_R) - f(u_L).
\end{equation}
Therefore
\begin{equation}
  s = \frac{f(u_R)-f(u_L)}{u_R - u_L}.
\end{equation}

This condition expresses conservation across the shock: the jump
moves at the speed required to balance the flux entering and leaving
the discontinuity.

\begin{remark}
For a function that is a classical solution away from finitely many $C^1$ discontinuity curves, the Rankine--Hugoniot condition on each curve is necessary and sufficient for it to be a weak solution, but it does not in general guarantee admissibility.
\end{remark}

\subsection{Characteristics and Information Flow}

For a smooth solution of $u_t + f(u)_x = 0$ we can write
\begin{equation}
  u_t + f'(u)\,u_x = 0.
\end{equation}
Thus the characteristic speed is
\begin{equation}
  \frac{dx}{dt} = f'(u).
\end{equation}

Characteristics are curves along which information travels.
A physically admissible shock should have characteristics
\emph{entering} the shock from both sides, so that information
is compressed there.
By contrast, if characteristics \emph{leave} the shock on both sides,
the discontinuity emits information, which is nonphysical because
the evolution should be determined by the initial data.
\begin{equation}
  \boxed{\text{Admissible shock: characteristics enter the shock.}}
\end{equation}
\begin{equation}
  \boxed{\text{Non-admissible shock: characteristics leave the shock.}}
\end{equation}

\subsection{Kru\v{z}kov Entropy Condition}

Kru\v{z}kov's entropy condition makes this intuition precise.

\begin{definition}[Kru\v{z}kov entropy solution]
A weak solution $u$ is an \emph{entropy solution} if for every
constant $k \in \mathbb{R}$:
\begin{equation}
  \partial_t |u - k|
  +
  \partial_x \Bigl(\operatorname{sgn}(u-k)\,\bigl(f(u)-f(k)\bigr)\Bigr)
  \le 0
\end{equation}
in the sense of distributions.
Here $\eta_k(u) = |u-k|$ is the \emph{Kru\v{z}kov entropy} and
$q_k(u) = \operatorname{sgn}(u-k)\,(f(u)-f(k))$ is the corresponding
\emph{entropy flux}.
\end{definition}

For smooth solutions the inequality is an equality.
The inequality matters only at shocks, where it prevents
discontinuities from producing information.



\subsection{Example: Burgers' Equation}

Consider the inviscid Burgers equation
\begin{equation}
  u_t + \left(\frac{u^2}{2}\right)_x = 0, \qquad
  f(u) = \frac{u^2}{2}, \quad f'(u) = u.
\end{equation}
Waves move with speed $u$.

\subsubsection{Admissible Burgers Shock}

Take Riemann data $u_L = 1$, $u_R = 0$. The Rankine--Hugoniot speed
is
\begin{equation}
  s = \frac{f(0)-f(1)}{0-1} = \frac{0 - \tfrac{1}{2}}{-1} = \frac{1}{2}.
\end{equation}
The characteristic speeds satisfy
\begin{equation}
  f'(u_L) = 1 > s = \tfrac{1}{2} > f'(u_R) = 0.
\end{equation}
Characteristics enter the shock from both sides, so this shock is
entropy-admissible. The entropy solution is
\begin{equation}
  u(x,t) = \begin{cases} 1, & x < \tfrac{1}{2}\,t, \\ 0, & x > \tfrac{1}{2}\,t. \end{cases}
\end{equation}
Physically, faster particles behind slower particles pile up and
produce a shock.

\subsubsection{Non-Admissible Burgers Shock}

Now reverse the data: $u_L = 0$, $u_R = 1$. The Rankine--Hugoniot
speed is again $s = \tfrac{1}{2}$, so the function
\begin{equation}
  u(x,t) = \begin{cases} 0, & x < \tfrac{1}{2}\,t, \\ 1, & x > \tfrac{1}{2}\,t \end{cases}
\end{equation}
satisfies the weak conservation law. However,
\begin{equation}
  f'(u_L) = 0 < s = \tfrac{1}{2} < f'(u_R) = 1,
\end{equation}
so characteristics move \emph{away} from the discontinuity. The shock
emits information and is not entropy-admissible.

The correct entropy solution is the rarefaction fan
\begin{equation}
  u(x,t) = \begin{cases} 0, & x/t < 0, \\ x/t, & 0 < x/t < 1, \\ 1, & x/t > 1. \end{cases}
\end{equation}

For the convex Burgers flux, the rule is:
\begin{equation}
  u_L > u_R \;\Rightarrow\; \text{admissible shock}, \qquad
  u_L < u_R \;\Rightarrow\; \text{rarefaction}.
\end{equation}

\subsection{Example: LWR with Greenshields}

The Lighthill--Whitham--Richards model is
\begin{equation}
  \rho_t + f(\rho)_x = 0,
\end{equation}
where $\rho(x,t)$ is traffic density. With the normalised Greenshields
flux
\begin{equation}
  f(\rho) = \rho(1-\rho), \qquad 0 \le \rho \le 1,
\end{equation}
the flux is strictly concave ($f''(\rho) = -2 < 0$) and the
characteristic speed is
\begin{equation}
  f'(\rho) = 1 - 2\rho.
\end{equation}
Low-density traffic has positive characteristic speed (disturbances
travel downstream), while high-density traffic has negative
characteristic speed (disturbances travel upstream). For example,
\begin{equation}
  f'(0.2) = 0.6, \qquad f'(0.8) = -0.6.
\end{equation}

\subsubsection{Admissible LWR Shock: Light Traffic Runs into a Jam}

Take $\rho_L = 0.2$ (light traffic) and $\rho_R = 0.8$ (dense
traffic). Since $f(0.2) = f(0.8) = 0.16$, the shock speed is
\begin{equation}
  s = \frac{f(0.8)-f(0.2)}{0.8-0.2} = \frac{0.16-0.16}{0.6} = 0.
\end{equation}
The Lax entropy condition is satisfied:
\begin{equation}
  f'(\rho_L) = 0.6 > s = 0 > f'(\rho_R) = -0.6.
\end{equation}
Characteristics enter the shock from both sides, so this is an
entropy-admissible shock. The solution is
\begin{equation}
  \rho(x,t) = \begin{cases} 0.2, & x < 0, \\ 0.8, & x > 0. \end{cases}
\end{equation}

\begin{figure}[h]
\centering
\begin{tikzpicture}[scale=1.0]
  \draw[->] (-3.2,0) -- (3.2,0) node[right] {$x$};
  \draw[->] (0,0) -- (0,3.4) node[above] {$t$};
  \draw[very thick] (0,0) -- (0,3.1) node[above right] {$s=0$};
  \foreach \T in {0.7,1.4,2.1,2.8}{
    \draw[->] ({-0.6*\T},0) -- (0,\T);
    \draw[->] ({0.6*\T},0) -- (0,\T);
  }
  \node at (-2.2,3.0) {\small $\rho_L=0.2,\;f'(\rho_L)=0.6$};
  \node at (2.2,3.0)  {\small $\rho_R=0.8,\;f'(\rho_R)=-0.6$};
\end{tikzpicture}
\caption{Admissible LWR shock: characteristics enter the shock from
both sides.}
\end{figure}
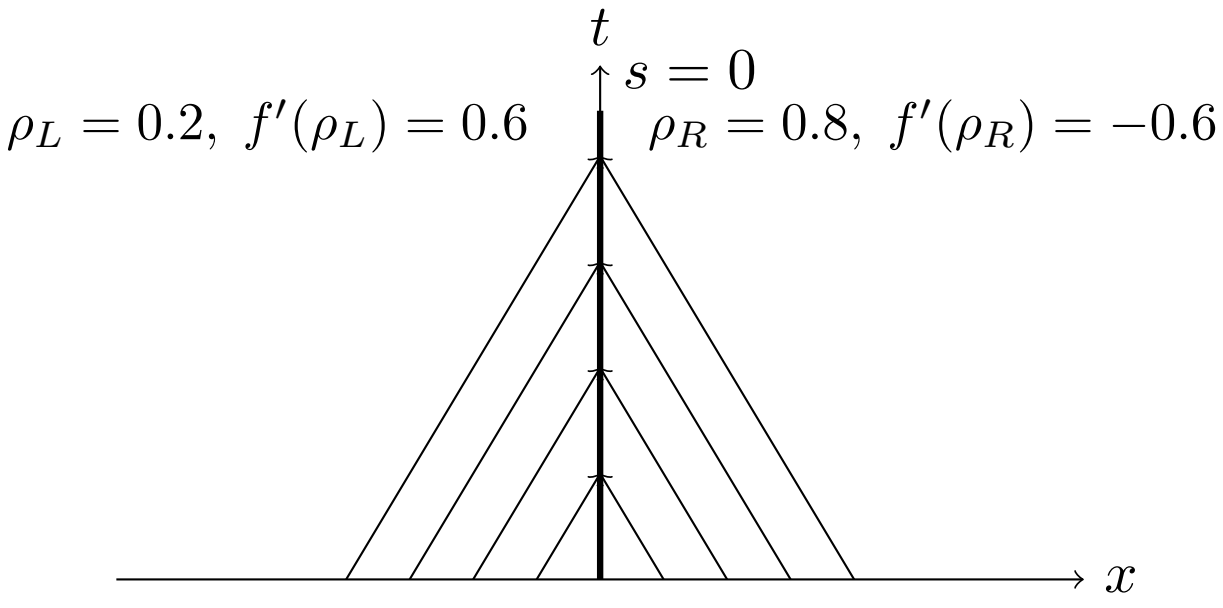

\subsubsection{Non-Admissible LWR Shock: Congestion instantaneously Clears}

Now reverse the data: $\rho_L = 0.8$ (dense) and $\rho_R = 0.2$
(light). Again $f(0.8) = f(0.2) = 0.16$, so
\begin{equation}
  s = \frac{f(0.2)-f(0.8)}{0.2-0.8} = 0.
\end{equation}
The stationary jump
\begin{equation}
  \rho(x,t) = \begin{cases} 0.8, & x < 0, \\ 0.2, & x > 0 \end{cases}
\end{equation}
satisfies Rankine--Hugoniot and is therefore a weak solution.
However,
\begin{equation}
  f'(\rho_L) = -0.6 < s = 0 < f'(\rho_R) = 0.6,
\end{equation}
so characteristics move \emph{away} from the discontinuity on both
sides. The Lax entropy condition is violated: the shock is
\textbf{not} entropy-admissible.

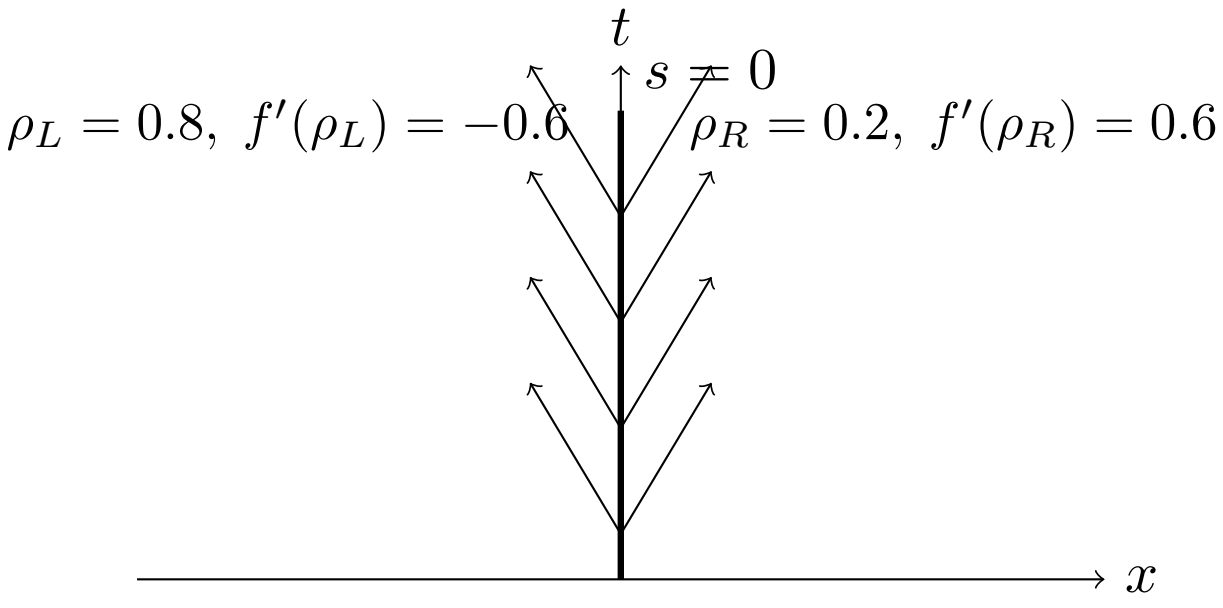
\begin{figure}[h]
\centering
\begin{tikzpicture}[scale=1.0]
  \draw[->] (-3.2,0) -- (3.2,0) node[right] {$x$};
  \draw[->] (0,0) -- (0,3.4) node[above] {$t$};
  \draw[very thick] (0,0) -- (0,3.1) node[above right] {$s=0$};
  \foreach \T in {0.3,1.0,1.7,2.4}{
    \draw[->] (0,\T) -- ({-0.6},{\T+1.0});
    \draw[->] (0,\T) -- ({0.6}, {\T+1.0});
  }
  \node at (-2.2,3.0) {\small $\rho_L=0.8,\;f'(\rho_L)=-0.6$};
  \node at (2.2,3.0)  {\small $\rho_R=0.2,\;f'(\rho_R)=0.6$};
\end{tikzpicture}
\caption{Non-admissible LWR shock: characteristics leave the shock on
both sides.}
\end{figure}

\subsubsection{Checking the Kru\v{z}kov Entropy Inequality}

We verify the failure of admissibility for the non-admissible LWR
shock. Choose $k = 0.5$, so $f(0.5) = 0.25$.

\medskip
\noindent\textbf{Left state} $\rho_L = 0.8$:
\begin{equation}
  q_k(\rho_L)
  = \operatorname{sgn}(0.8-0.5)\,\bigl(f(0.8)-f(0.5)\bigr)
  = 1\cdot(0.16-0.25)
  = -0.09.
\end{equation}

\noindent\textbf{Right state} $\rho_R = 0.2$:
\begin{equation}
  q_k(\rho_R)
  = \operatorname{sgn}(0.2-0.5)\,\bigl(f(0.2)-f(0.5)\bigr)
  = (-1)\cdot(0.16-0.25)
  = 0.09.
\end{equation}

Therefore
\begin{equation}
  [q_k] = q_k(\rho_R) - q_k(\rho_L) = 0.09 - (-0.09) = 0.18.
\end{equation}
Also
\begin{equation}
  [\eta_k]
  = |\rho_R - k| - |\rho_L - k|
  = |0.2-0.5| - |0.8-0.5|
  = 0.3 - 0.3 = 0.
\end{equation}
Since $s = 0$,
\begin{equation}
  [q_k] - s\,[\eta_k] = 0.18 - 0 = 0.18 > 0.
\end{equation}
The entropy condition $[q_k] - s\,[\eta_k] \le 0$ is \textbf{violated}.

\subsubsection{The Correct Entropy Solution: Rarefaction Fan}

For $\rho_L = 0.8$ and $\rho_R = 0.2$, the admissible solution is a
rarefaction fan. The fan is found by solving $f'(\rho) = x/t$, i.e.\
$1 - 2\rho = x/t$, giving
\begin{equation}
  \rho = \frac{1}{2}\!\left(1 - \frac{x}{t}\right).
\end{equation}
The fan boundaries travel at speeds $f'(0.8) = -0.6$ (left) and
$f'(0.2) = 0.6$ (right), so the entropy solution is
\begin{equation}
  \rho(x,t) = \begin{cases}
    0.8, & x/t < -0.6, \\[4pt]
    \dfrac{1}{2}\!\left(1-\dfrac{x}{t}\right), & -0.6 < x/t < 0.6, \\[8pt]
    0.2, & x/t > 0.6.
  \end{cases}
\end{equation}

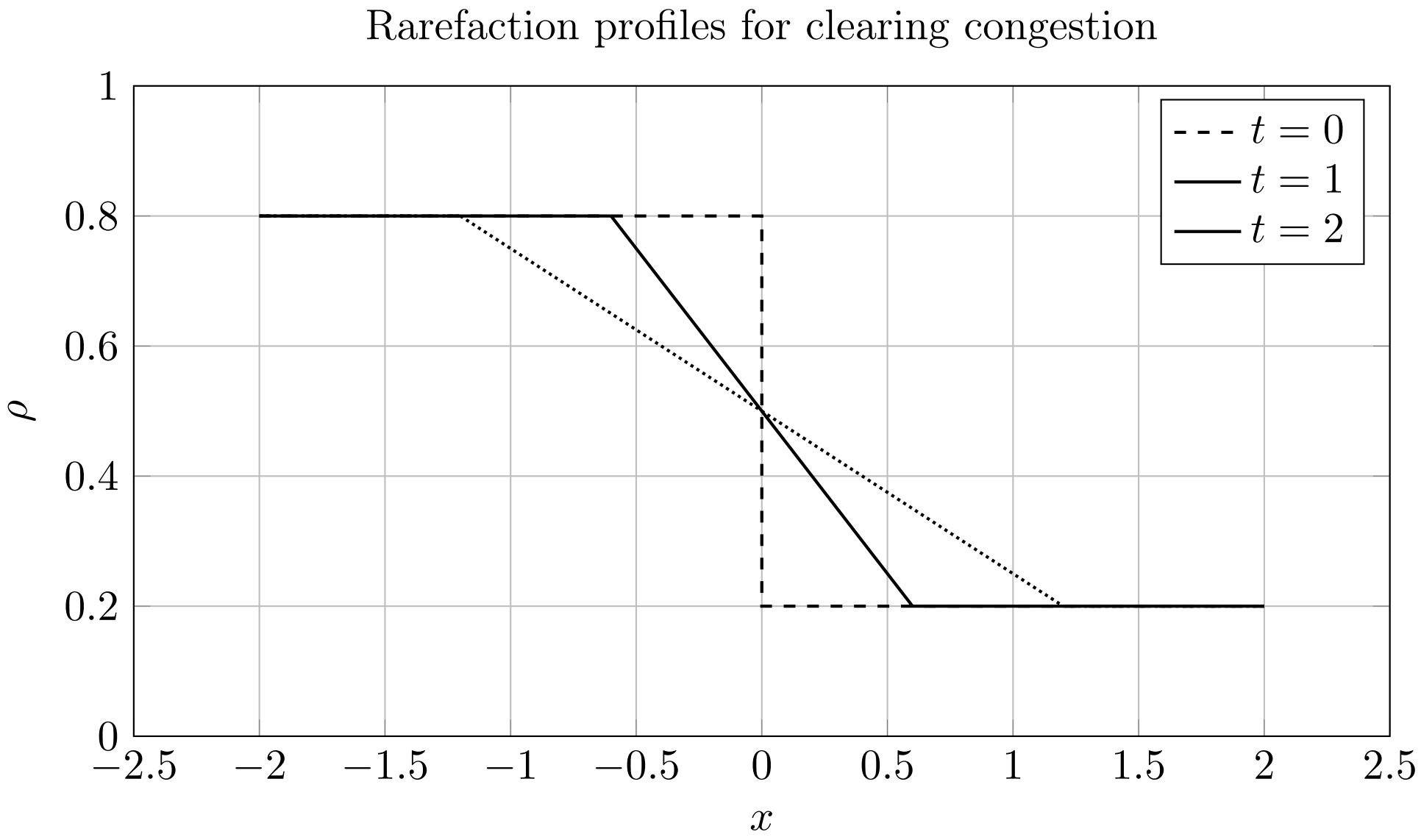
\begin{figure}[h]
\centering
\begin{tikzpicture}
\begin{axis}[
  width=0.78\textwidth,
  height=0.45\textwidth,
  xlabel={$x$}, ylabel={$\rho$},
  xmin=-2.5, xmax=2.5, ymin=0, ymax=1,
  grid=both,
  title={Rarefaction profiles for clearing congestion}
]
  \addplot[thick, dashed]
    coordinates {(-2,0.8)(0,0.8)(0,0.2)(2,0.2)};
  \addlegendentry{$t=0$}

  \addplot[thick, domain=-2:-0.6,   samples=2]  {0.8};
  \addplot[thick, domain=-0.6:0.6,  samples=80] {0.5*(1-x)};
  \addplot[thick, domain=0.6:2,     samples=2]  {0.2};
  \addlegendentry{$t=1$}

  \addplot[thick, densely dotted, domain=-2:-1.2,  samples=2]  {0.8};
  \addplot[thick, densely dotted, domain=-1.2:1.2, samples=80] {0.5*(1-x/2)};
  \addplot[thick, densely dotted, domain=1.2:2,    samples=2]  {0.2};
  \addlegendentry{$t=2$}
\end{axis}
\end{tikzpicture}
\caption{Density profiles for the admissible rarefaction fan at
$t=0,1,2$.  The transition zone widens linearly in time.}
\end{figure}

\subsection{Physical Meaning in Traffic}

\subsubsection*{Admissible rarefaction: the jam dissolves progressively}

Cars near the front of the jam begin accelerating first. The
information that the road ahead is clear travels \emph{backward}
through the congested region at speed $f'(0.8) = -0.6\,v_{\max}$.
Cars farther back in the queue do not know the jam has cleared until
this release wave reaches them.

The fan width grows like
\begin{equation}
  f'(0.2)\,t - f'(0.8)\,t = 0.6\,t - (-0.6\,t) = 1.2\,t.
\end{equation}
Including dimensional velocity through
$f(\rho) = v_{\max}\,\rho(1-\rho/\rho_{\max})$,
the fan width becomes $1.2\,v_{\max}\,t$.
For $v_{\max} = 120$ km/h and $t = 5$ min,
\begin{equation}
  1.2\,v_{\max}\,t
  = 1.2 \times 120 \times \tfrac{5}{60}
  = 12 \text{ km}.
\end{equation}
So after five minutes the transition region spans about $12$ km.

\subsubsection*{Non-admissible expansion shock: physically impossible}

The expansion shock says that the boundary between dense and free
traffic stays locked at $x=0$ forever. This is physically
unrealistic: cars in the congested region have no way to know the road
ahead is clear, because the characteristics point away from the
interface. The shock would need to emit information into both regions,
which violates the correct direction of information flow.

The non-admissible shock is a mathematical artifact: it conserves
cars, but it does not represent a physically meaningful evolution.



\subsection{Summary of Examples}

\begin{center}
\renewcommand{\arraystretch}{1.4}
\begin{tabular}{lccc}
  \toprule
  Situation & Weak solution? & Entropy-admissible? & Correct solution \\
  \midrule
  Burgers, $u_L > u_R$                        & Yes & Yes & Shock \\
  Burgers, $u_L < u_R$ (shock)      & Yes & No  & Rarefaction \\
  LWR concave, $\rho_L < \rho_R$              & Yes & Yes & Shock / jam front \\
  LWR concave, $\rho_L > \rho_R$ (shock) & Yes & No & Rarefaction \\
  \bottomrule
\end{tabular}
\end{center}

\section{Experimental implementation details}
\label{app:experiments}

This appendix records implementation-level details corresponding to
Section~\ref{sec:experiments}.  The purpose is to make clear how the numerical
losses, rollouts, and diagnostics are evaluated without tying the main article
text to a particular repository layout.

\subsection{Training and evaluation loop}

For each flow and seed, the benchmark performs the following sequence.
\begin{enumerate}[leftmargin=*]
  \item Generate or load exact Lax--Hopf training, validation, and test datasets.
  \item Evaluate each classical baseline from the test initial conditions.
  \item For every neural stencil, flux parametrization, and objective, train a
  neural finite-volume model on the training tensor.
  \item Roll out the trained neural model from each test initial condition on
  the same time grid as the reference tensor.
  \item Aggregate accuracy, admissibility, oscillation, and timing diagnostics.
\end{enumerate}
Although validation trajectories are generated, the reported run does not use a
validation subset for optimization, checkpoint selection, or early stopping.
Consequently, the weak and entropy-weak results are not selected using exact
validation labels.

\subsection{Compact polynomial tests}

The weak and entropy losses use compact spatial polynomial tests.  For weak
training, the polynomial degree is $d=50$.  Coefficients are sampled uniformly
from $[-1/2,1/2]$.  The last two coefficients are set to zero before
multiplication by $(x-x_{\min})(x-x_{\max})$, which enforces vanishing values at
the spatial boundaries.  The signed test is normalized by its grid RMS:
\[
  p \leftarrow
  \frac{p}{\sqrt{\operatorname{mean}_j p(x_j)^2}+10^{-12}}.
\]
For entropy tests, the signed polynomial is squared, producing a nonnegative
spatial test $p^2$.  Cell integrals are computed from the polynomial
antiderivative for signed weak tests and by trapezoidal quadrature for squared
entropy tests.  The test bank is resampled every 50 epochs.

\subsection{Neural architectures and parameter counts}

All neural fluxes use a one-dimensional convolutional architecture with hidden
width 64, depth 4, and SiLU activations.  The parameter counts in the reported
configuration are
\[
\begin{array}{lr}
\toprule
\text{Variant} & \text{parameters}\\
\midrule
\text{NFV$^1_3$} & 12{,}737\\
\text{NFV$^1_5$} & 12{,}865\\
\text{NFV$^5_5$} & 13{,}889\\
\bottomrule
\end{array}
\]
The reported parameter count changes with stencil and history length, but not with the training objective. 

\subsection{Optimization and checkpointing}

Neural models are trained with Adam, learning rate $10^{-3}$, batch size 32, and
global gradient-norm clipping at 1.  The clipping value is fixed across neural
methods and is used only to stabilize optimization through long autoregressive
rollouts.  Checkpoints store the model state, optimizer state, scheduler state,
training epoch, training log, and best observed metric.  The reported benchmark
does not use early stopping.

\section{Per-metric tables}
\label{app:metric-tables}

\begin{table}
\centering
\caption{Mean one-sided Kru\v{z}kov entropy violation. Best per flow is bold. (NFV$^1_3$ + baselines).}
\label{tab:entropy_violation_mean_NFV$^1_3$_baselines}
\small
\begin{tabular}{lrrrrr}
\toprule
Flux & EUNFV & Supervised NFV & Weak UNFV & Godunov & WENO5 \\
\midrule
greenshields & \textbf{3.596e-03} & 9.696e-03 & 1.649e-02 & \textit{3.629e-03} & 5.724e-03 \\
skewed\_triangular & \textit{3.132e-03} & 1.929e-02 & 4.007e-03 & \textbf{2.322e-03} & 1.103e-02 \\
trapezoidal & 1.460e-03 & 2.053e-02 & 1.472e-03 & \textbf{5.356e-04} & \textit{7.409e-04} \\
triangular & \textit{3.325e-03} & 1.094e-02 & 4.508e-03 & \textbf{2.424e-03} & 7.327e-03 \\
underwood & \textbf{8.251e-04} & 5.537e-03 & 9.695e-03 & \textit{9.146e-04} & 1.566e-03 \\
\bottomrule
\end{tabular}%
\end{table}

\begin{table}
\centering
\caption{Mean one-sided Kru\v{z}kov entropy violation. Best per flow is bold. (NFV$^1_5$ + baselines).}
\label{tab:entropy_violation_mean_NFV$^1_5$_baselines}
\small
\begin{tabular}{lrrrrr}
\toprule
Flux & EUNFV & Supervised NFV & Weak UNFV & Godunov & WENO5 \\
\midrule
greenshields & \textbf{3.072e-03} & 2.639e-02 & 1.453e-02 & \textit{3.629e-03} & 5.724e-03 \\
skewed\_triangular & \textit{2.971e-03} & 4.920e-02 & 5.705e-03 & \textbf{2.322e-03} & 1.103e-02 \\
trapezoidal & 1.631e-03 & 2.646e-03 & 1.686e-03 & \textbf{5.356e-04} & \textit{7.409e-04} \\
triangular & \textit{4.557e-03} & 1.665e-02 & 5.223e-03 & \textbf{2.424e-03} & 7.327e-03 \\
underwood & \textbf{7.752e-04} & 2.306e-02 & 1.022e-02 & \textit{9.146e-04} & 1.566e-03 \\
\bottomrule
\end{tabular}%
\end{table}

\begin{table}
\centering
\caption{Mean one-sided Kru\v{z}kov entropy violation. Best per flow is bold. (NFV$^5_5$ + baselines).}
\label{tab:entropy_violation_mean_NFV$^5_5$_baselines}
\small
\begin{tabular}{lrrrrr}
\toprule
Flux & EUNFV & Supervised NFV & Weak UNFV & Godunov & WENO5 \\
\midrule
greenshields & \textbf{3.170e-03} & 3.007e-02 & 9.892e-03 & \textit{3.629e-03} & 5.724e-03 \\
skewed\_triangular & \textit{3.307e-03} & 5.319e-02 & 5.961e-03 & \textbf{2.322e-03} & 1.103e-02 \\
trapezoidal & 1.530e-03 & 2.532e-03 & 1.711e-03 & \textbf{5.356e-04} & \textit{7.409e-04} \\
triangular & \textit{4.234e-03} & 2.856e-02 & 1.477e-02 & \textbf{2.424e-03} & 7.327e-03 \\
underwood & \textbf{7.749e-04} & 2.748e-02 & 8.347e-03 & \textit{9.146e-04} & 1.566e-03 \\
\bottomrule
\end{tabular}%
\end{table}
\begin{table}
\centering
\caption{Mean spacetime L2 error. Best per flow is bold. (NFV$^1_3$ + baselines).}
\label{tab:l2_NFV$^1_3$_baselines}
\small
\begin{tabular}{lrrrrr}
\toprule
Flux & EUNFV & Supervised NFV & Weak UNFV & Godunov & WENO5 \\
\midrule
greenshields & \textit{1.324e-01} & 1.503e-01 & 1.440e-01 & 1.412e-01 & \textbf{1.273e-01} \\
skewed\_triangular & 7.496e-02 & \textit{5.877e-02} & 7.468e-02 & 7.253e-02 & \textbf{4.728e-02} \\
trapezoidal & \textit{4.277e-02} & 7.931e-02 & 4.314e-02 & \textbf{3.271e-02} & 5.125e-02 \\
triangular & 5.377e-02 & \textit{4.568e-02} & 5.776e-02 & 5.752e-02 & \textbf{3.999e-02} \\
underwood & \textit{4.297e-02} & 4.604e-02 & 4.432e-02 & 4.475e-02 & \textbf{3.830e-02} \\
\bottomrule
\end{tabular}%
\end{table}

\begin{table}
\centering
\caption{Mean spacetime L2 error. Best per flow is bold. (NFV$^1_5$ + baselines).}
\label{tab:l2_NFV$^1_5$_baselines}
\small
\begin{tabular}{lrrrrr}
\toprule
Flux & EUNFV & Supervised NFV & Weak UNFV & Godunov & WENO5 \\
\midrule
greenshields & \textit{1.367e-01} & 1.544e-01 & 1.475e-01 & 1.412e-01 & \textbf{1.273e-01} \\
skewed\_triangular & 7.218e-02 & \textit{5.240e-02} & 7.021e-02 & 7.253e-02 & \textbf{4.728e-02} \\
trapezoidal & 4.517e-02 & \textit{3.966e-02} & 4.564e-02 & \textbf{3.271e-02} & 5.125e-02 \\
triangular & 6.162e-02 & \textit{4.464e-02} & 6.774e-02 & 5.752e-02 & \textbf{3.999e-02} \\
underwood & 4.248e-02 & 4.433e-02 & \textbf{3.744e-02} & 4.475e-02 & \textit{3.830e-02} \\
\bottomrule
\end{tabular}%
\end{table}

\begin{table}
\centering
\caption{Mean spacetime L2 error. Best per flow is bold. (NFV$^5_5$ + baselines).}
\label{tab:l2_fv55_baselines}
\small
\begin{tabular}{lrrrrr}
\toprule
Flux & EUNFV & Supervised NFV & Weak UNFV & Godunov & WENO5 \\
\midrule
greenshields & \textit{1.377e-01} & 1.658e-01 & 1.577e-01 & 1.412e-01 & \textbf{1.273e-01} \\
skewed\_triangular & 7.115e-02 & \textbf{4.702e-02} & 7.273e-02 & 7.253e-02 & \textit{4.728e-02} \\
trapezoidal & 4.392e-02 & \textit{4.195e-02} & 4.543e-02 & \textbf{3.271e-02} & 5.125e-02 \\
triangular & 5.843e-02 & \textit{4.190e-02} & 7.236e-02 & 5.752e-02 & \textbf{3.999e-02} \\
underwood & 4.309e-02 & 4.441e-02 & \textit{4.111e-02} & 4.475e-02 & \textbf{3.830e-02} \\
\bottomrule
\end{tabular}%
\end{table}
\begin{table}
\centering
\caption{Mean squared spacetime error. Best per flow is bold. (NFV$^1_3$ + baselines).}
\label{tab:mse_fv31_baselines}
\small
\begin{tabular}{lrrrrr}
\toprule
Flux & EUNFV & Supervised NFV & Weak UNFV & Godunov & WENO5 \\
\midrule
greenshields & \textit{1.753e-02} & 2.259e-02 & 2.072e-02 & 1.995e-02 & \textbf{1.621e-02} \\
skewed\_triangular & 5.619e-03 & \textit{3.453e-03} & 5.576e-03 & 5.260e-03 & \textbf{2.236e-03} \\
trapezoidal & \textit{1.829e-03} & 6.290e-03 & 1.861e-03 & \textbf{1.070e-03} & 2.627e-03 \\
triangular & 2.891e-03 & \textit{2.086e-03} & 3.336e-03 & 3.309e-03 & \textbf{1.599e-03} \\
underwood & \textit{1.847e-03} & 2.119e-03 & 1.964e-03 & 2.003e-03 & \textbf{1.467e-03} \\
\bottomrule
\end{tabular}%
\end{table}

\begin{table}
\centering
\caption{Mean squared spacetime error. Best per flow is bold. (NFV$^1_5$ + baselines).}
\label{tab:mse_fv51_baselines}
\small
\begin{tabular}{lrrrrr}
\toprule
Flux & EUNFV & Supervised NFV & Weak UNFV & Godunov & WENO5 \\
\midrule
greenshields & \textit{1.869e-02} & 2.385e-02 & 2.175e-02 & 1.995e-02 & \textbf{1.621e-02} \\
skewed\_triangular & 5.210e-03 & \textit{2.746e-03} & 4.929e-03 & 5.260e-03 & \textbf{2.236e-03} \\
trapezoidal & 2.040e-03 & \textit{1.573e-03} & 2.083e-03 & \textbf{1.070e-03} & 2.627e-03 \\
triangular & 3.796e-03 & \textit{1.993e-03} & 4.588e-03 & 3.309e-03 & \textbf{1.599e-03} \\
underwood & 1.804e-03 & 1.965e-03 & \textbf{1.402e-03} & 2.003e-03 & \textit{1.467e-03} \\
\bottomrule
\end{tabular}%
\end{table}

\begin{table}
\centering
\caption{Mean squared spacetime error. Best per flow is bold. (NFV$^5_5$ + baselines).}
\label{tab:mse_fv55_baselines}
\small
\begin{tabular}{lrrrrr}
\toprule
Flux & EUNFV & Supervised NFV & Weak UNFV & Godunov & WENO5 \\
\midrule
greenshields & \textit{1.896e-02} & 2.747e-02 & 2.487e-02 & 1.995e-02 & \textbf{1.621e-02} \\
skewed\_triangular & 5.062e-03 & \textbf{2.211e-03} & 5.289e-03 & 5.260e-03 & \textit{2.236e-03} \\
trapezoidal & 1.929e-03 & \textit{1.760e-03} & 2.064e-03 & \textbf{1.070e-03} & 2.627e-03 \\
triangular & 3.414e-03 & \textit{1.756e-03} & 5.236e-03 & 3.309e-03 & \textbf{1.599e-03} \\
underwood & 1.856e-03 & 1.973e-03 & \textit{1.690e-03} & 2.003e-03 & \textbf{1.467e-03} \\
\bottomrule
\end{tabular}%
\end{table}
\begin{table}
\centering
\caption{Inference time per trajectory in seconds. Best per flow is bold. (NFV$^1_3$ + baselines).}
\label{tab:inference_time_sec_per_trajectory_fv31_baselines}
\small
\begin{tabular}{lrrrrr}
\toprule
Flux & EUNFV & Supervised NFV & Weak UNFV & Godunov & WENO5 \\
\midrule
greenshields & \textbf{6.602e-04} & 7.690e-04 & \textit{6.659e-04} & 8.598e-03 & 6.014e-01 \\
skewed\_triangular & 1.644e-03 & \textbf{1.407e-03} & \textit{1.642e-03} & 1.820e-02 & 1.281e+00 \\
trapezoidal & 7.243e-04 & \textit{7.228e-04} & \textbf{7.066e-04} & 1.537e-02 & 9.646e-01 \\
triangular & \textit{7.069e-04} & 7.216e-04 & \textbf{6.905e-04} & 9.348e-03 & 6.365e-01 \\
underwood & \textit{4.488e-04} & \textbf{4.431e-04} & 4.559e-04 & 8.951e-03 & 6.232e-01 \\
\bottomrule
\end{tabular}%
\end{table}

\begin{table}
\centering
\caption{Inference time per trajectory in seconds. Best per flow is bold. (NFV$^1_5$ + baselines).}
\label{tab:inference_time_sec_per_trajectory_fv51_baselines}
\small
\begin{tabular}{lrrrrr}
\toprule
Flux & EUNFV & Supervised NFV & Weak UNFV & Godunov & WENO5 \\
\midrule
greenshields & 6.745e-04 & \textbf{6.641e-04} & \textit{6.648e-04} & 8.598e-03 & 6.014e-01 \\
skewed\_triangular & \textit{1.503e-03} & \textbf{1.407e-03} & \textbf{1.407e-03} & 1.820e-02 & 1.281e+00 \\
trapezoidal & \textbf{7.194e-04} & 7.326e-04 & \textit{7.325e-04} & 1.537e-02 & 9.646e-01 \\
triangular & \textit{7.048e-04} & 7.085e-04 & \textbf{7.036e-04} & 9.348e-03 & 6.365e-01 \\
underwood & \textit{4.533e-04} & 4.574e-04 & \textbf{4.496e-04} & 8.951e-03 & 6.232e-01 \\
\bottomrule
\end{tabular}%
\end{table}

\begin{table}
\centering
\caption{Inference time per trajectory in seconds. Best per flow is bold. (NFV$^5_5$ + baselines).}
\label{tab:inference_time_sec_per_trajectory_fv55_baselines}
\small
\begin{tabular}{lrrrrr}
\toprule
Flux & EUNFV & Supervised NFV & Weak UNFV & Godunov & WENO5 \\
\midrule
greenshields & \textbf{6.696e-04} & 7.848e-04 & \textit{7.118e-04} & 8.598e-03 & 6.014e-01 \\
skewed\_triangular & 1.653e-03 & \textbf{1.466e-03} & \textit{1.514e-03} & 1.820e-02 & 1.281e+00 \\
trapezoidal & \textbf{7.249e-04} & \textit{7.385e-04} & 7.497e-04 & 1.537e-02 & 9.646e-01 \\
triangular & \textbf{7.306e-04} & 7.481e-04 & \textit{7.470e-04} & 9.348e-03 & 6.365e-01 \\
underwood & \textbf{4.582e-04} & 5.302e-04 & \textit{4.703e-04} & 8.951e-03 & 6.232e-01 \\
\bottomrule
\end{tabular}%
\end{table}
\begin{table}
\centering
\caption{Total-variation excess diagnostic. Best per flow is bold. (NFV$^1_3$ + baselines).}
\label{tab:tv_excess_mean_fv31_baselines}
\small
\begin{tabular}{lrrrrr}
\toprule
Flux & EUNFV & Supervised NFV & Weak UNFV & Godunov & WENO5 \\
\midrule
greenshields & 9.315e-02 & 1.027e+00 & 4.406e+00 & \textit{2.417e-03} & \textbf{3.873e-04} \\
skewed\_triangular & 2.369e-02 & 3.048e-01 & 5.554e-02 & \textbf{2.817e-03} & \textit{1.422e-02} \\
trapezoidal & 3.386e-02 & 1.171e-01 & 3.916e-02 & \textit{6.485e-03} & \textbf{1.271e-03} \\
triangular & 3.038e-02 & 2.075e-01 & 3.961e-02 & \textbf{6.639e-03} & \textit{1.341e-02} \\
underwood & 5.172e-02 & 5.896e-01 & 1.284e+00 & \textbf{1.157e-04} & \textit{9.573e-04} \\
\bottomrule
\end{tabular}%
\end{table}

\begin{table}
\centering
\caption{Total-variation excess diagnostic. Best per flow is bold. (NFV$^1_5$ + baselines).}
\label{tab:tv_excess_mean_fv51_baselines}
\small
\begin{tabular}{lrrrrr}
\toprule
Flux & EUNFV & Supervised NFV & Weak UNFV & Godunov & WENO5 \\
\midrule
greenshields & 5.468e-01 & 9.643e-01 & 3.408e+00 & \textit{2.417e-03} & \textbf{3.873e-04} \\
skewed\_triangular & 9.069e-02 & 3.418e-01 & 4.755e-01 & \textbf{2.817e-03} & \textit{1.422e-02} \\
trapezoidal & 6.398e-01 & 5.658e-02 & 8.769e-01 & \textit{6.485e-03} & \textbf{1.271e-03} \\
triangular & 1.316e-01 & 3.410e-01 & 3.351e-01 & \textbf{6.639e-03} & \textit{1.341e-02} \\
underwood & 7.256e-02 & 4.938e-01 & 8.516e-01 & \textbf{1.157e-04} & \textit{9.573e-04} \\
\bottomrule
\end{tabular}%
\end{table}

\begin{table}
\centering
\caption{Total-variation excess diagnostic. Best per flow is bold. (NFV$^5_5$ + baselines).}
\label{tab:tv_excess_mean_fv55_baselines}
\small
\begin{tabular}{lrrrrr}
\toprule
Flux & EUNFV & Supervised NFV & Weak UNFV & Godunov & WENO5 \\
\midrule
greenshields & 5.527e-01 & 1.031e+00 & 3.355e+00 & \textit{2.417e-03} & \textbf{3.873e-04} \\
skewed\_triangular & 6.695e-02 & 3.199e-01 & 2.750e-01 & \textbf{2.817e-03} & \textit{1.422e-02} \\
trapezoidal & 4.621e-01 & 8.729e-02 & 9.403e-01 & \textit{6.485e-03} & \textbf{1.271e-03} \\
triangular & 8.179e-02 & 2.756e-01 & 2.475e+00 & \textbf{6.639e-03} & \textit{1.341e-02} \\
underwood & 9.627e-02 & 4.870e-01 & 7.210e-01 & \textbf{1.157e-04} & \textit{9.573e-04} \\
\bottomrule
\end{tabular}%
\end{table}

\newpage

\section{Additional qualitative results}
\label{app:additional-experiments}

\begin{figure}[htbp]
  \centering
  \includegraphics[width=\textwidth]{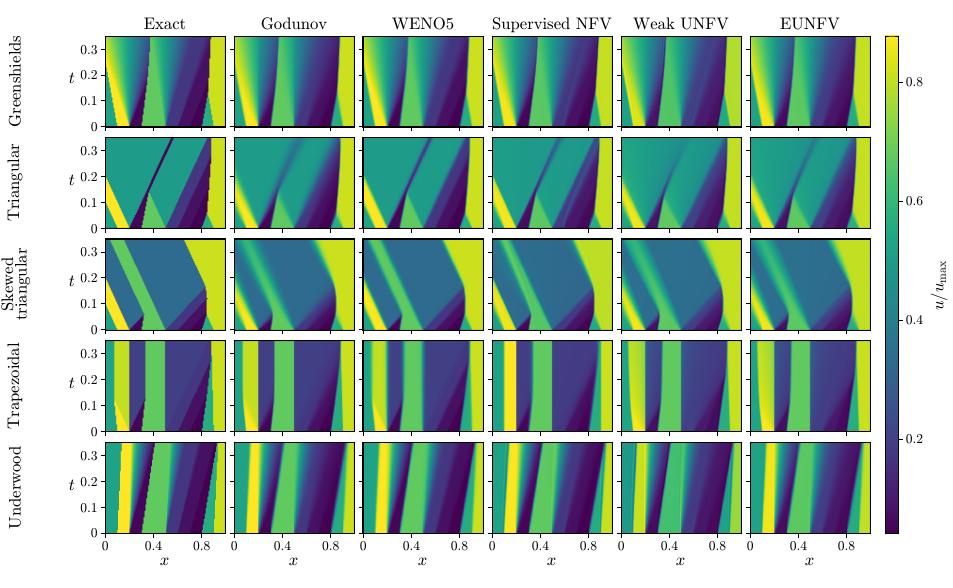}
  \caption{Space-time solution for one test trajectory (ten-segment piecewise-constant
    initial datum) with the NFV$^1_3$ stencil. Rows: the five LWR fluxes. Columns: exact
    Lax--Hopf reference, the two classical baselines, and the three neural training
    objectives. Horizontal axis: $x\in[0,1]$; vertical axis: $t\in[0,0.35]$; colour:
    normalized density $u/u_{\max}$. Supervised NFV produces spurious stripes near the
    shocks of the triangular and skewed-triangular fluxes, and both supervised NFV and
    weak UNFV do so for the Underwood flux, whereas EUNFV stays close to Godunov.}
  \label{fig:app-solution-matrix-fv31}
\end{figure}

Figure~\ref{fig:app-solution-matrix-fv31} shows a representative test solution for every flux and method.  These plots are useful for diagnosing whether low aggregate error corresponds to correct shock placement or to a visually oscillatory solution.



%
%

\end{document}